\documentclass[12pt]{article}

\usepackage{amsmath,amssymb,amsthm,mathtools}
\usepackage{enumitem}

\usepackage{booktabs}
\usepackage{tikz}
\usepackage{hyperref}
\hypersetup{hidelinks}
\usetikzlibrary{arrows.meta,fit,backgrounds,positioning}
\theoremstyle{definition}
\newtheorem{theorem}{Theorem}[section]
\newtheorem{lemma}[theorem]{Lemma}

\newtheorem{definition}[theorem]{Definition}

\numberwithin{equation}{section} 

\title{Hamilton Extendability of Matchings in Hypercubes\thanks{This research was partially supported by the National Natural Science Foundation of China (No.~12261071).}}
\author{Huazhong L\"{u}$^{1}$\thanks{Corresponding author.} and Tingzeng Wu$^{2}$\\[4pt]
{\small $^{1}$School of Mathematical Sciences,}\\
{\small University of Electronic Science and Technology of China,}\\
{\small Chengdu, Sichuan 611731, P.R. China}\\
{\small E-mail: lvhz@uestc.edu.cn}\\[4pt]
{\small $^{2}$School of Mathematics and Statistics, Qinghai Minzu University,}\\
{\small Xining, Qinghai 810007, P.R. China}\\
{\small E-mail: mathtzwu@163.com}}
\date{}

\begin{document}

\maketitle


\begin{abstract}
The Ruskey--Savage conjecture asks whether every matching in the $n$-dimensional hypercube $Q_n$ ($n\ge 2$) can be extended to a Hamilton cycle. For general matchings, the best known bound for large $n$ is $n^2/16+n/4$, established by Dvo\v{r}\'ak and Fink [J. Graph Theory 90 (2019), 123--136]. In this paper, we prove that for all integers $n\ge 2$, every matching $M\subseteq E(Q_n)$ with $|M|\le\lfloor n^2/12+2n/15\rfloor$ extends to a Hamilton cycle of $Q_n$, improving the leading quadratic coefficient from $1/16$ to $1/12$. While the cases $n\le 40$ follow from known linear bounds, our proof for $n\ge 41$ decomposes $Q_n$ into $4$-dimensional subcubes, balances the matching endpoints in each subcube, and then extends the balanced matching to a Hamilton cycle of $Q_n$.

\vskip 0.1in


\end{abstract}

\section{Introduction}
\label{sec:introduction}

The $n$-dimensional hypercube $Q_n$ is the graph on the binary words of length $n$ in which two vertices are adjacent if and only if they differ in exactly one coordinate. Its Hamilton cycles, equivalently cyclic binary Gray codes, have been studied extensively in combinatorics and computer science \cite{ChenShin1987,Savage1997}. Although $Q_n$ contains a Hamilton cycle for every $n\ge 2$, deciding when a prescribed set of edges extends to a Hamilton cycle is much more challenging. Given $P\subseteq E(Q_n)$, a necessary condition for $P$ to be contained in a Hamilton cycle of $Q_n$ (unless $P$ itself is a Hamilton cycle) is that $P$ forms a linear forest, that is, a vertex-disjoint union of paths. It is therefore natural to ask what additional size or structural conditions on $P$ guarantee a Hamilton extension.

For general prescribed linear forests in $Q_n$, Caha and Koubek~\cite{CahaKoubek2006} proved that every linear forest with at most $n$ edges extends to a Hamilton cycle of $Q_n$. Dvo\v{r}\'ak~\cite{Dvorak2005} improved this threshold to $2n-3$ for all $n\ge 2$, which is sharp for every $n\ge 3$ since Caha and Koubek~\cite{CahaKoubek2006} constructed a linear forest of $2n-2$ edges in $Q_n$ contained in no Hamilton cycle. Dvo\v{r}\'ak and Gregor~\cite{DvorakGregor2007} further characterized when a prescribed edge set of size at most $2n-4$ extends to a Hamilton path between two specified vertices of $Q_n$. Analogous prescribed-edge extension problems have also been investigated in other interconnection networks, including $k$-ary $n$-cubes \cite{Stewart2011,YangZhang2022TPDS} and balanced hypercubes \cite{Cheng2019BalancedPrescribed,LuWang2019Balanced}. From a complexity-theoretic perspective, L\"u and Wu~\cite{LuWu2026NP} recently proved that deciding whether a prescribed spanning linear forest with no isolated vertices extends to a Hamilton cycle of $Q_n$ is NP-complete.

A particularly important special case occurs when the prescribed edge set is a matching. Ruskey and Savage \cite{RuskeySavage1993} conjectured that every matching of $Q_n$ ($n\ge 2$) extends to a Hamilton cycle. Although this conjecture remains open in general, substantial progress has been made for several classes of matchings. In particular, Fink~\cite{FINK2007} proved the special case for perfect matchings, known as Kreweras' conjecture, and also noted that the Ruskey--Savage conjecture holds for $n\in\{2,3,4\}$. Wang and Sun~\cite{WANG2019} later strengthened Fink's theorem by showing that every perfect matching of $Q_n$, $n\geq 4$, extends to at least two Hamilton cycles, and Wang and Zhao~\cite{FWWZ} verified the Ruskey--Savage conjecture for $Q_5$.

Beyond these special classes, several size bounds are known to guarantee that a matching in $Q_n$ extends to a Hamilton cycle. Wang and Zhang~\cite{WangZhang2014} proved that every matching of size at most $2n-1$ extends to a Hamilton cycle, and later improved this bound to $3n-10$ for $n\ge 4$~\cite{Wang2016small}. Dvo\v{r}\'ak and Fink~\cite{Dvorak2019} achieved the first quadratic bound by proving that every matching $M\subseteq E(Q_n)$ with $|M|\le\frac{n^2}{16}+\frac{n}{4}$ extends to a Hamilton cycle of $Q_n$. Their proof combines a theorem of Wiener~\cite{Wiener2007}, a decomposition into low-dimensional subcubes, and an inductive extension procedure once the matching endpoints have been balanced across the subcubes. More recently, Ali et al. \cite{AliAliYang2026Size} strengthened the linear bound to $|M|\le 4n-21$ for $n\ge 6$. In other directions, several structural conditions and extensions to long cycles have also been obtained. Wang and Wang~\cite{SWFW} proved that a matching $M$ in $Q_n$ ($n\geq 6$) using at most five directions extends to a Hamilton cycle whenever $|M|<10\cdot 2^{n-5}$, and Fink and Hotmar \cite{FinkHotmar2026FiveDirections} subsequently removed the size restriction altogether. In addition, Dvo\v{r}\'ak \cite{Dvorak2016LongCycles} used a sparse $Q_4$-decomposition to show that every matching of size less than $n^2/12+n/4+1/2$ extends to a cycle visiting at least three quarters of the vertices of $Q_n$, while Fink and M\"utze~\cite{FinkMutze2025LongCycles} proved that every matching of $Q_n$ ($n\ge 2$) extends to a cycle visiting at least two thirds of the vertices. Nevertheless, for extending matchings with arbitrary directions to Hamilton cycles, the quadratic bound of Dvo\v{r}\'ak and Fink has remained the best known for large $n$.

In this paper, we improve the leading coefficient in the quadratic bound of Dvo\v{r}\'ak and Fink for extending matchings in $Q_n$ to Hamilton cycles. Our main result is the following.

\begin{theorem}\label{thm:main}
For all integers $n\ge 2$, every matching $M\subseteq E(Q_n)$ satisfying
\[
    |M|\le\left\lfloor\frac{n^2}{12}+\frac{2n}{15}\right\rfloor
\]
can be extended to a Hamilton cycle of $Q_n$.
\end{theorem}

The low-dimensional cases of Theorem~\ref{thm:main} follow directly from known results. For $n=2,3$ the bound is at most $1$ and the statement is immediate. For $n=4,5$ it follows from Wang and Zhang \cite{Wang2016small}, and for $6\le n\le 40$ we have $\lfloor n^2/12+2n/15\rfloor\le 4n-21$, so the bound of Ali et al.~\cite{AliAliYang2026Size} applies. Our new argument is therefore required for $n\ge 41$.

For $n\ge 41$, our proof decomposes $Q_n$ into $4$-dimensional subcubes and proceeds in two main stages. First, we use Wiener's theorem~\cite{Wiener2007} to choose a $Q_4$-partition in which every subcube contains at most five vertices of $V(M)$, and then augment $M$ by a vertex-disjoint matching so that the endpoint set is balanced in every $Q_4$-subcube. This balancing step is formulated as an integral flow problem on the quotient hypercube $Q_{n-4}$, where the required cut conditions are verified by exact integer and rational arithmetic for $41\le n\le 142$ and by a uniform analytic argument for $n\ge 143$. Second, we show that every matching balanced on all $Q_4$-subcubes extends to a Hamilton cycle of $Q_n$, without requiring the subcubes linked by matching edges to form a single connected component. This global extension relies on an exhaustive local verification on the fixed graph $Q_4$ together with a Hamilton path of $Q_{n-4}$ that connects the resulting components into a tree of bounded local degree.

The remainder of the paper is organized as follows. Section~\ref{sec:preliminary} introduces the notation and preliminary results used throughout the paper. Section~\ref{sec:balancing} establishes the $Q_4$-balancing theorem for $n\ge 41$. Section~\ref{sec:q4transition} proves the finite transition lemma on $Q_4$. Section~\ref{sec:stitching} presents the global extension theorem for subcube-balanced matchings. Finally, Section~\ref{sec:main-proof} completes the proof of Theorem~\ref{thm:main}.

\section{Preliminaries}\label{sec:preliminary}
The $n$-dimensional hypercube $Q_n$ has vertex set $V(Q_n)=\{0,1\}^n$, where two vertices are adjacent if and only if they differ in exactly one coordinate. For a vertex set $X$, let $K(X)$ denote the complete graph on $X$. In particular, we write $K(Q_n):=K(V(Q_n))$. To distinguish the original edges of the hypercube from the other edges of $K(Q_n)$, an edge of $Q_n$ will be called a \emph{short edge}. For $v\in V(Q_n)$, let $|v|$ denote its Hamming weight and define
$\chi(v)=(-1)^{|v|}$. Write
\[
    V^+(Q_n)=\{v:\chi(v)=1\},
    \qquad
    V^-(Q_n)=\{v:\chi(v)=-1\}.
\]
A set $X\subseteq V(Q_n)$ is \emph{balanced} if $|X\cap V^+(Q_n)|=|X\cap V^-(Q_n)|$. A matching $M\subseteq E(K(Q_n))$ is balanced if its endpoint set $V(M)$ is balanced. A matching $M\subseteq E(K(Q_n))$ is \emph{$K(Q_n)$-extendable} if there exists a Hamilton cycle $C$ of $K(Q_n)$ such that $M\subseteq E(C)$ and $E(C)\setminus M \subseteq E(Q_n)$. For $D \subseteq [n]$, fixing all coordinates outside $D$ partitions $Q_n$ into $|D|$-dimensional subcubes, denoted by $Q_D(x)$ for $x \in \{0,1\}^{n-|D|}$, and we let $\mathcal{S}_D := \{Q_D(x) : x \in \{0,1\}^{n-|D|}\}$. Contracting each subcube $Q_D(x) \in \mathcal{S}_D$ to a single vertex yields a quotient graph naturally isomorphic to $Q_{n-|D|}$, with $Q_D(x)$ corresponding to the vertex $x \in V(Q_{n-|D|})$. Throughout this paper, we identify this quotient graph with $Q_{n-|D|}$.

For a family of subcubes $\mathcal{S}$, we let $V(\mathcal{S})$ denote the union of their vertex sets. For a vertex set $X \subseteq V(Q_n)$, we use $X_D(u)$ to denote its intersection with a subcube, $X \cap V(Q_D(u))$. For a graph $G$ and disjoint vertex sets $A,B\subseteq V(G)$, let $e_G(A,B)$ denote the number of edges of $G$ with one endpoint in $A$ and the other in $B$, and let $e_G(A):=|E(G[A])|$ denote the number of edges induced by $A$. When $G$ is clear from the context, we omit the subscript and simply write
$e(A,B)$ and $e(A)$, and for $A \subseteq V(G)$ we write $\bar{A} := V(G) \setminus A$.

\begin{definition}
Let $\mathcal S$ be a family of pairwise vertex-disjoint subcubes and let $M$ be a matching in $K(V(\mathcal S))$. The \emph{interconnection graph} $I(\mathcal S,M)$ has vertex set $\mathcal S$, where distinct $Q,R\in\mathcal S$ are adjacent whenever $M$ contains an edge joining a vertex of $Q$ to a vertex of $R$.
\end{definition}

For a subcube $Q$, we let $M(Q)$ denote the set of edges in $M$ with both endpoints in $Q$. For disjoint subcubes $Q$ and $R$, we let $M(Q, R)$ denote the set of edges in $M$ with one endpoint in $Q$ and the other in $R$. We extend this notation naturally to families of subcubes, writing $M(\mathcal{S})$ for the edges of $M$ with both endpoints in the union of subcubes in $\mathcal{S}$, and $M(Q, \mathcal{S})$ for the edges crossing between $Q$ and the union of subcubes in $\mathcal{S}$.

We will use the following standard logarithmic form of the edge-isoperimetric inequality for the hypercube (cf.~\cite{Harper1964}). We include a short self-contained proof for completeness.

\begin{lemma}
\label{lem:edge-boundary}
Let $A \subseteq V(Q_q)$ be a nonempty subset of size $a$. Then $e_{Q_q}(A,\bar A)\ge a\bigl(q-\log_2 a\bigr)$.
\end{lemma}

\begin{proof}
It suffices to prove that $e_{Q_q}(A)\le\frac{a\log_2 a}{2}$. We proceed by induction on $q$. The assertion is immediate for
$q=0$.

For $q\ge1$, split $Q_q$ along one coordinate into two copies
$Q_{q-1}^0$ and $Q_{q-1}^1$, and put
\[
    A_i=A\cap V(Q_{q-1}^i),
    \qquad
    a_i=|A_i|,
    \qquad i\in\{0,1\}.
\]
Without loss of generality, assume $a_0\le a_1$. Since the edges between $Q_{q-1}^0$ and $Q_{q-1}^1$ form a perfect matching, at most $a_0$ of them have both endpoints in $A$. Hence
\[
    e_{Q_q}(A)
    \le
    e_{Q_{q-1}^0}(A_0)
    +
    e_{Q_{q-1}^1}(A_1)
    +
    a_0.
\]

If $a_0=0$, then all edges of $Q_q[A]$ lie in
$Q_{q-1}^1$, and the induction hypothesis gives
\[
    e_{Q_q}(A)
    =
    e_{Q_{q-1}^1}(A_1)
    \le
    \frac{a_1\log_2a_1}{2}
    =
    \frac{a\log_2a}{2}.
\]
Hence we may assume that $a_0>0$.

By the induction hypothesis,
\[
    e_{Q_q}(A)
    \le
    \frac12
    \bigl(
        a_0\log_2a_0
        +
        a_1\log_2a_1
    \bigr)
    +a_0.
\]

Since $A=A_0\cup A_1$, we have $a=a_0+a_1$. Let
$x=\frac{a_0}{a}\in(0,1/2]$. Substituting $a_0=ax$ and $a_1=a(1-x)$ into the preceding upper bound, it remains to verify that
\[
    -x\log_2x-(1-x)\log_2(1-x)\ge 2x.
\]
The function $h(x)=-x\log_2x-(1-x)\log_2(1-x)-2x$ is concave on $[0,1/2]$ and satisfies $h(0)=h(1/2)=0$. Hence $h(x)\ge0$ on $[0,1/2]$, and therefore $e_{Q_q}(A)\le\frac{a\log_2a}{2}$.

Finally, since $Q_q$ is $q$-regular, $aq=2e_{Q_q}(A)+e_{Q_q}(A,\bar A)$. Consequently,
\[
    e_{Q_q}(A,\bar A)
    \ge
    aq-a\log_2a
    =
    a\bigl(q-\log_2a\bigr),
\]
as required.
\end{proof}

To handle small values of $n$ in the proof of our main theorem, we use the following results.

\begin{theorem}[\cite{Wang2016small}]
\label{thm:3n-10}
For $n\ge4$, every matching of $Q_n$ of size at most $3n-10$ is contained in a Hamilton cycle of $Q_n$.
\end{theorem}

\begin{theorem}[\cite{AliAliYang2026Size}]
\label{thm:4n-21}
For $n\ge6$, every matching of $Q_n$ of size at most $4n-21$ is contained in a Hamilton cycle of $Q_n$.
\end{theorem}

The bound in Theorem~\ref{thm:main} satisfies
\[
    \left\lfloor\frac{n^2}{12}+\frac{2n}{15}\right\rfloor
    \le
    \begin{cases}
        3n-10, & 4\le n\le5,\\
        4n-21, & 6\le n\le40.
    \end{cases}
\]
At $n=41$, the new bound is $145>143=4\cdot41-21$. It therefore suffices to establish the new construction for $n\ge41$.

For the construction of the four-dimensional subcube decomposition, we use the following theorem of Wiener.

\begin{theorem}[\cite{Wiener2007}]
\label{thm:wiener}
Let $X\subseteq V(Q_n)$ have size $s\ge2n$, and let
\[
    d
    =
    \left\lceil
        \frac{n^2}{2s-n-2}
    \right\rceil.
\]
Then there exists $D\subseteq[n]$ with $|D|=d$ such that every
$D$-subcube contains at most $d+1$ vertices of $X$.
\end{theorem}

We also use the following result of Dvo\v{r}\'ak and Fink.

\begin{theorem}[\cite{Dvorak2019}]
\label{thm:q4local}
Every balanced matching in $K(Q_4)$ is $K(Q_4)$-extendable.
\end{theorem}


\section{Balancing a four-dimensional decomposition}\label{sec:balancing}

Throughout this section, let $n\ge41$
and let $M\subseteq E(Q_n)$ be a matching with
\[
    m:=|M|
    \le
    b_n
    :=
    \left\lfloor
        \frac{n^2}{12}+\frac{2n}{15}
    \right\rfloor.
\]
Set $q := n - 4$ and $S := V(M)$, and let $S^+ := S \cap V^+(Q_n)$ and $S^- := S \cap V^-(Q_n)$.
Since every edge of $Q_n$ joins the two bipartition classes, $|S^+|=|S^-|=m$.

\subsection{Heavy vertices and a sparse \texorpdfstring{$Q_4$}{Q4}-partition}

Define
\[
H^+
=
\left\{
    v\in V^+(Q_n)\setminus S:
    |N(v)\cap S^-|
    \ge
    \frac{5n}{6}
\right\},
\]
and symmetrically
\[
H^-
=
\left\{
    v\in V^-(Q_n)\setminus S:
    |N(v)\cap S^+|
    \ge
    \frac{5n}{6}
\right\}.
\] 
Put $H:=H^+\cup H^-$. The vertices in $H$ are the free vertices whose neighborhoods are unusually dense in the opposite parity class of $S$.  We first show that there are very few such vertices.

\begin{lemma}\label{lem:heavy}
The sets $H^+$ and $H^-$ satisfy $|H^+|, |H^-| < n/8$. Moreover, $|H^+|, |H^-| < 7n/60$ whenever $n \ge 61$.
\end{lemma}

\begin{proof}
By symmetry, it suffices to prove the assertion for $H^+$. Let $h:=|H^+|$ and, for $y\in S^-$, put $d_y:=|N(y)\cap H^+|$.

Also let
\[
    I:=e_{Q_n}(H^+,S^-)=\sum_{y\in S^-}d_y.
\]
By the definition of $H^+$,
\[
    I\ge \frac{5n}{6}h.
\]

Any two distinct vertices of the same parity in $Q_n$ have at most two common neighbors.  Hence
\[
    \sum_{y\in S^-}\binom{d_y}{2}
    \le
    2\binom h2
    =
    h(h-1).
\]
Since $d\le 1+\binom d2$ for every nonnegative integer $d$, we obtain
\[
    I
    =
    \sum_{y\in S^-}d_y
    \le
    m+
    \sum_{y\in S^-}\binom{d_y}{2}
    \le
    m+h(h-1).
\]
Define $Q(t) := t^2 - \left(\frac{5n}{6} + 1\right)t + m$. Then the preceding bounds yield
\begin{equation}\label{eq:heavy-quadratic}
    Q(h) = h^2 - \left(\frac{5n}{6} + 1\right)h + m \ge 0.
\end{equation}

We next show that $h \le n/4$. Using
\[
    \sum_{y\in S^-}d_y^2
    =
    I+
    2\sum_{y\in S^-}\binom{d_y}{2}
    \le
    nh+2h(h-1)
    \le
    nh+2h^2,
\]
together with Cauchy--Schwarz, gives $I^2\le m(nh+2h^2)$.

If $h=0$, this is trivial. Assume therefore that $h>0$. Then $I\ge \frac{5nh}{6}$, which implies $I^2 \ge \frac{25}{36}n^2h^2$. Combined with the upper bound on $I^2$, this yields
\[
    h
    \left(
        \frac{25}{36}n^2-2m
    \right)
    \le
    mn.
\]
Since
\[
    m
    \le
    \frac{n^2}{12}+\frac{2n}{15}
    =
    \frac{n(5n+8)}{60},
\]
we have
\[
    \frac{25}{36}n^2-2m
    \ge
    \frac{n(95n-48)}{180},
\]
and consequently
\begin{equation}\label{eq:heavy-coarse}
    h
    \le
    \frac{3n(5n+8)}{95n-48}
    \le
    \frac n4.
\end{equation}

Since $Q$ attains its minimum at $t = \frac{5n}{12} + \frac{1}{2} > \frac{n}{4}$, it is decreasing on $[0, n/4]$. Moreover,
\[
\begin{aligned}
    Q\!\left(\frac n8\right)
    &\le
    \frac{n^2}{64}
    -
    \left(\frac{5n}{6}+1\right)\frac n8
    +
    \frac{n^2}{12}+\frac{2n}{15}\\
    &=
    -\frac{n^2}{192}+\frac n{120}
    <0.
\end{aligned}
\]
Together with \eqref{eq:heavy-quadratic} and
\eqref{eq:heavy-coarse}, this forces $h<n/8$.

For $n\ge61$, the same argument applied at $7n/60$ gives the sharper bound, since
\[
    Q\!\left(\frac{7n}{60}\right)
    \le -\frac{n^2}{3600}+\frac n{60}
    =\frac{n(60-n)}{3600}<0.
\]
\end{proof}

We next bound the total number of matching endpoints and heavy vertices. Put

\[
    s_0
    :=
    \left\lfloor
        \frac{n^2}{6}+\frac n2
    \right\rfloor.
\]

\begin{lemma}\label{lem:wiener-room}
The set $S\cup H$ satisfies $|S\cup H|\le s_0$.
\end{lemma}

\begin{proof}
For $n\ge61$, Lemma~\ref{lem:heavy} gives
\[
    |S\cup H|=2m+|H|
    <\frac{n^2}{6}+\frac{4n}{15}+\frac{7n}{30}
    =\frac{n^2}{6}+\frac n2.
\]
Since $|S\cup H|$ is an integer, this proves the assertion in this range.

For $41 \le n \le 60$, let $h \in \{|H^+|, |H^-|\}$, and define $h_0(n)$ by
\[
\begin{array}{c|cccc}
    n & 41\text{--}43 & 44\text{--}51 & 52\text{--}59 & 60\\
    \hline
    h_0(n) & 4 & 5 & 6 & 7
\end{array}
\]
Define $\overline{Q}_n(t) := t^2 - \left(\frac{5n}{6} + 1\right)t + b_n$, obtained by replacing $m$ with $b_n$ in the polynomial $Q(t)$ from the proof of Lemma~\ref{lem:heavy}. Since $m \le b_n$, we have $Q(t) \le \overline{Q}_n(t)$ for all $t$. A direct check verifies that $\overline{Q}_n(h_0(n) + 1) < 0$ for every $41 \le n \le 60$, and hence $Q(h_0(n) + 1) \le \overline{Q}_n(h_0(n) + 1) < 0$. Because $h_0(n) + 1 \le 8 < n/4$, $Q$ is decreasing on $[0, n/4]$, and $h \le n/4$ satisfies $Q(h) \ge 0$, this forces $h < h_0(n) + 1$, so $h \le h_0(n)$ since $h$ is an integer. Direct verification for all $41 \le n \le 60$ gives $2b_n + 2h_0(n) \le s_0$, and therefore $|S \cup H| \le 2b_n + |H^+| + |H^-| \le s_0$.
\end{proof}

The next lemma gives the four-dimensional decomposition used throughout the remainder of the proof.

\begin{lemma}\label{lem:q4partition}
There exist a set $D\subseteq[n]$ with $|D|=4$ and a set $W\supseteq S\cup H$ with $|W|=s_0$ such that every $Q\in\mathcal S_D$ satisfies
$|W\cap V(Q)|\le5$. In particular, $|S\cap V(Q)|\le5$ for every $Q\in\mathcal S_D$.
\end{lemma}

\begin{proof}
By Lemma \ref{lem:wiener-room}, extend $S\cup H$ to a set $W$ of size $s_0$. Since $n\ge41$, we have $s_0\ge2n$. Moreover,
\[
    \frac{n^2}{3}-4
    \le
    2s_0-n-2
    <
    \frac{n^2}{3}.
\]
For $n\ge41$,
\[
    \frac{n^2}{3}-4
    \ge
    \frac{n^2}{4},
\]
and therefore
\[
    3
    <
    \frac{n^2}{2s_0-n-2}
    \le
    4.
\]
Hence Theorem~\ref{thm:wiener} applies to $W$ with $d=4$ and yields the required set $D$.

\end{proof}

\subsection{Free vertices and the balancing network}

Fix $D \subseteq [n]$ with $|D| = 4$ and $W \supseteq S \cup H$ as given by Lemma~\ref{lem:q4partition}, so that every $Q \in \mathcal{S}_D$ is a $4$-dimensional subcube satisfying $|W \cap V(Q)| \le 5$. For $Q \in \mathcal{S}_D$, define $p^+(Q) := |S^+ \cap V(Q)|$, $p^-(Q) := |S^- \cap V(Q)|$, and $\delta(Q) := p^+(Q) - p^-(Q)$. Thus $\delta(Q)$ measures the parity imbalance of $S$ inside $Q$.

\begin{lemma}\label{lem:safeports}
Let $Q \in \mathcal{S}_D$. If $\delta(Q) < 0$, then $Q$ contains at least $-\delta(Q)$ positive vertices $v \notin W$ such that $|N(v) \setminus (V(Q) \cup S)| > n/6 - 4$. If $\delta(Q) > 0$, the symmetric assertion holds.
\end{lemma}
\begin{proof}
Assume that $\delta(Q) < 0$, so $p^-(Q) > p^+(Q)$. Since $S^- \cap V(Q) \subseteq W \cap V(Q)$ and $|W \cap V(Q)| \le 5$, we have $|W \cap V^+(Q)| \le 5 - p^-(Q)$. As $Q \cong Q_4$ contains eight positive vertices,
\[
    |V^+(Q) \setminus W| \ge 8 - (5 - p^-(Q)) = p^-(Q) + 3 \ge p^-(Q) - p^+(Q) = -\delta(Q).
\]
Every $v \in V^+(Q) \setminus W$ lies outside $H^+$ because $H \subseteq W$. Hence $|N(v) \cap S^-| < 5n/6$, so $v$ has more than $n/6$ neighbors outside $S$. At most four of these neighbors lie in $Q$, which proves the first assertion. The case $\delta(Q) > 0$ is symmetric.
\end{proof}

For $x\in V(Q_{n-4})$, let $Q_x$ denote the corresponding member of $\mathcal S_D$. Put $\alpha_x:=(-\delta(Q_x))_+$ and $\beta_x:=(\delta(Q_x))_+$, where $(z)_+:=\max\{z,0\}$.  Since $\sum_x\delta(Q_x)=0$, we have $\Delta:=\sum_x\alpha_x=\sum_x\beta_x$. We now construct the auxiliary network $\mathcal{N}$, whose vertex set is $\{s, t\} \cup V(Q_{n-4}) \cup (V(Q_n)\setminus S)$, where $s$ is a source and $t$ is a sink. An edge of $Q_n$ is called $D$-external if its dimension belongs to $[n]\setminus D$. We define the arcs and capacities as follows.
\begin{itemize}
    \item For each $x \in V(Q_{n-4})$ with $\alpha_x>0$, add an arc $s\to x$ of capacity $\alpha_x$.  For each $x \in V(Q_{n-4})$ with $\beta_x>0$, add an arc $x\to t$ of capacity $\beta_x$.
    \item For each $x \in V(Q_{n-4})$, add an arc $x \to u$ of capacity $1$ for every $u \in V^+(Q_x) \setminus S$, and add an arc $v \to x$ of capacity $1$ for every $v \in V^-(Q_x) \setminus S$.
    \item For each $D$-external edge $uv$ of $Q_n$, directed from its positive endpoint $u$ to its negative endpoint $v$, with $u,v\notin S$, add an arc $u\to v$ of capacity $\Delta+1$.
\end{itemize}

\begin{lemma}
\label{lem:flowequiv}
The network $\mathcal N$ admits a flow of value $\Delta$ if and only if there exists a matching $F\subseteq E(Q_n)$ such that
$V(F)\cap V(M)=\emptyset$, every edge of $F$ is $D$-external, and $V(M\cup F)\cap V(Q)$
is balanced for every $Q\in\mathcal S_D$.
\end{lemma}

\begin{proof}
Suppose first that $\mathcal N$ has a flow $f$ of value $\Delta$. By integrality, we may assume that $f$ is integral. Let $F$ be the set of $D$-external edges carrying positive flow. Since each vertex in $V(Q_n) \setminus S$ is joined to a unique quotient vertex by a single arc of capacity $1$, flow conservation implies that every vertex of $Q_n$ is incident with at most one edge of $F$, so $F$ is a matching with $V(F) \cap V(M) = \emptyset$.

Since $f$ has value $\Delta = \sum_x \alpha_x = \sum_x \beta_x$, every arc incident with $s$ or $t$ is saturated. For each $x \in V(Q_{n-4})$, let $o_x$ be the number of flow-carrying arcs $x \to u$ with $u \in V^+(Q_x) \setminus S$, and let $i_x$ be the number of flow-carrying arcs $v \to x$ with $v \in V^-(Q_x) \setminus S$. Flow conservation at $x$ gives $\alpha_x + i_x = o_x + \beta_x$, and hence $o_x - i_x = \alpha_x - \beta_x = -\delta(Q_x)$. Therefore the imbalance of $V(M\cup F)\cap V(Q_x)$ is $\delta(Q_x)+o_x-i_x=0$.

Conversely, suppose $F$ has the stated properties. For each edge $uv \in F$ with $u \in V^+(Q_x) \setminus S$ and $v \in V^-(Q_y) \setminus S$, send one unit of flow along the path $x \to u \to v \to y$. Since $F$ is a matching, every arc of the form $x \to u$ or $v \to y$ carries at most one unit of flow, and for each $x \in V(Q_{n-4})$ the counts $o_x := |V(F) \cap V^+(Q_x)|$ and $i_x := |V(F) \cap V^-(Q_x)|$ equal the outflow from $x$ to $Q_x$ and the inflow to $x$ from $Q_x$, respectively. The balancing condition for $V(M \cup F) \cap V(Q_x)$ gives $o_x - i_x = \alpha_x - \beta_x$, so sending $\alpha_x$ units of flow along $s \to x$ whenever $\alpha_x > 0$ and $\beta_x$ units along $x \to t$ whenever $\beta_x > 0$ yields a feasible $s$-$t$ flow of value $\Delta$.
\end{proof}

\subsection{The exact cut condition}
By Lemma~\ref{lem:flowequiv}, our main objective is now reduced to ensuring that the network $\mathcal N$ admits a flow of value $\Delta$. By the max-flow min-cut theorem, this is equivalent to verifying that every $s$-$t$ cut in $\mathcal N$ has capacity at least $\Delta$. We shall translate this network-theoretic cut condition back into bipartite matchings in $Q_n$.
For $A \subseteq V(Q_{n-4})$, write $\bar A := V(Q_{n-4}) \setminus A$, and define
\[
    X_A := \bigcup_{x \in A} \bigl(V^+(Q_x) \setminus S\bigr) \qquad\text{and}\qquad Y_{\bar A} := \bigcup_{y \in \bar A} \bigl(V^-(Q_y) \setminus S\bigr).
\]

Let $G_A$ be the bipartite graph with bipartition
$(X_A,Y_{\bar A})$ whose edges are the $D$-external edges of $Q_n$ joining $X_A$ to $Y_{\bar A}$. For a graph $G$, let $\nu(G)$ denote its matching number.

\begin{lemma}
\label{lem:cutcriterion}
The network $\mathcal N$ has a flow of value $\Delta$ if and only if
\begin{equation}\label{eq:cutcond}
    \nu(G_A) \ge \left(-\sum_{x\in A}\delta(Q_x)\right)_+
\end{equation}
for every $A\subseteq V(Q_{n-4})$.
\end{lemma}

\begin{proof}
Since the cut $(\{s\}, V(\mathcal N) \setminus \{s\})$ has capacity $\Delta$, the max-flow min-cut theorem implies that $\mathcal N$ admits a flow of value $\Delta$ if and only if every $s$-$t$ cut $(U, \bar U)$ of $\mathcal N$ (where $s \in U$ and $t \in \bar U := V(\mathcal N) \setminus U$) has capacity $\operatorname{cap}(U, \bar U) \ge \Delta$. Since every $D$-external arc has capacity $\Delta + 1$, it suffices to consider $s$-$t$ cuts $(U, \bar U)$ with no $D$-external arc from $U$ to $\bar U$.

For any such cut $(U, \bar U)$, set $A := U \cap V(Q_{n-4})$ and $\bar A := V(Q_{n-4}) \setminus A$. The arcs incident with $s$ or $t$ that cross from $U$ to $\bar U$ are precisely $s \to x$ for $x \in \bar A$ with $\alpha_x > 0$ and $x \to t$ for $x \in A$ with $\beta_x > 0$, contributing
\[
    \sum_{x \in \bar A} \alpha_x + \sum_{x \in A} \beta_x = \Delta - \sum_{x \in A} \alpha_x + \sum_{x \in A} \beta_x
\]
to $\operatorname{cap}(U, \bar U)$. Next, set $C := (X_A \cap \bar U) \cup (Y_{\bar A} \cap U)$. Since no $D$-external arc crosses from $U$ to $\bar U$, no edge $uv \in E(G_A)$ with $u \in X_A$ and $v \in Y_{\bar A}$ can satisfy both $u \in U$ and $v \in \bar U$, so either $u \in X_A \cap \bar U \subseteq C$ or $v \in Y_{\bar A} \cap U \subseteq C$. Thus $C$ is a vertex cover of $G_A$. Moreover, each $u \in X_A \cap \bar U$ contributes a unit-capacity arc from $A$ to $u$ crossing from $U$ to $\bar U$, and each $v \in Y_{\bar A} \cap U$ contributes a unit-capacity arc from $v$ to $\bar A$ crossing from $U$ to $\bar U$. By K\H{o}nig's theorem, $|C| \ge \nu(G_A)$, and hence
\[
    \operatorname{cap}(U, \bar U) \ge \Delta - \sum_{x \in A} \alpha_x + \sum_{x \in A} \beta_x + \nu(G_A).
\]

Conversely, for any $A \subseteq V(Q_{n-4})$, let $C$ be a minimum vertex cover of $G_A$, so $|C| = \nu(G_A)$ by K\H{o}nig's theorem. Define an $s$-$t$ cut $(U, \bar U)$ by setting
\[
    U := \{s\} \cup A \cup (X_A \setminus C) \cup (Y_{\bar A} \cap C) \cup \bigcup_{x \in A} \bigl(V^-(Q_x) \setminus S\bigr)
\]
and $\bar U := V(\mathcal N) \setminus U$. Then every free positive vertex in $U$ lies in $X_A \setminus C$ and every free negative vertex in $\bar U$ lies in $Y_{\bar A} \setminus C$, so no $D$-external arc crosses from $U$ to $\bar U$ because $C$ covers $E(G_A)$. The unit-capacity arcs crossing from $U$ to $\bar U$ are precisely those corresponding to $C$, and therefore
\[
    \operatorname{cap}(U, \bar U) = \Delta - \sum_{x \in A} \alpha_x + \sum_{x \in A} \beta_x + \nu(G_A).
\]

Consequently, every $s$-$t$ cut of $\mathcal N$ has capacity at least $\Delta$ if and only if
\[
    \nu(G_A) \ge \sum_{x \in A} \alpha_x - \sum_{x \in A} \beta_x = -\sum_{x \in A} \delta(Q_x)
\]
for every $A \subseteq V(Q_{n-4})$. Since $\nu(G_A) \ge 0$, this completes the proof.
\end{proof}

The next normalization uses the symmetry between the two bipartition classes. It is important that the complement operation below is performed together with a global interchange of the parity labels.

\begin{lemma}\label{lem:parityreversal}
If inequality \eqref{eq:cutcond} fails for some subset of $V(Q_{n-4})$, then, after possibly interchanging the roles of $V^+(Q_n)$ and $V^-(Q_n)$, there exists a violating set $A \subseteq V(Q_{n-4})$ such that $1 \le a := |A| \le 2^{n-5}$ and $\nu(G_A) \le r - 1$, where $r := -\sum_{x \in A} \delta(Q_x) > 0$.
\end{lemma}

\begin{proof}
Take a set $A \subseteq V(Q_{n-4})$ violating \eqref{eq:cutcond}. Then
\[
    \nu(G_A)
    <
    \left(
        -\sum_{x\in A}\delta(Q_x)
    \right)_+.
\]
In particular,
\[
    r=
    -\sum_{x\in A}\delta(Q_x)
    >0.
\]
Since both $r$ and $\nu(G_A)$ are integers, we have $\nu(G_A)\le r-1$. If $|A|\le2^{n-5}$, then $A$ already has all the required properties.

Suppose $|A|>2^{n-5}$. Interchange the two parity classes throughout the construction. This replaces every $\delta(Q_x)$ by $-\delta(Q_x)$, reverses the orientation of the arcs, and interchanges the two bipartition classes of $G_A$. In the parity-reversed formulation, the set $\bar A$ has required imbalance
\[
    -\sum_{x\in\bar A}(-\delta(Q_x))
    =
    \sum_{x\in\bar A}\delta(Q_x)
    =
    -\sum_{x\in A}\delta(Q_x)
    =
    r,
\]
because $\sum_{x \in V(Q_{n-4})}\delta(Q_x) = 0$. The bipartite graph corresponding to $\bar{A}$ is simply $G_A$ with the two bipartition classes interchanged, and therefore it has the same matching number. Thus $\bar A$ is violating in the parity-reversed formulation and $|\bar A|\le2^{n-5}$. Relabeling the two parity classes gives the stated normalization.
\end{proof}

\subsection{Refined estimates for a violating cut}

Assume, for contradiction, that $A$ is a normalized violating set as in Lemma \ref{lem:parityreversal}. Define
\[
    U_A
    :=
    \bigcup_{x\in A}V(Q_x),
    \qquad
    U_{\bar A}
    :=
    \bigcup_{x\in\bar A}V(Q_x).
\]
Let $P:=|S^+\cap U_A|$ and $T:=|S^-\cap U_A|$. Then
\begin{equation}\label{eq:TminusP}
    T - P = r.
\end{equation}
Since every 4-dimensional subcube contains at most five vertices of $S$, $P+T\le5a$, and therefore
\[
    P\le\frac{5a-r}{2}.
\]

Let $C$ be a minimum vertex cover of $G_A$.  By K\H{o}nig's theorem, $|C|=\nu(G_A)\le r-1$. Write $\xi:=|C\cap X_A|$ and $\eta:=|C\cap Y_{\bar A}|$. Thus
\begin{equation}
    \xi+\eta\le r-1.
\label{eq:xieta}
\end{equation}
Define $\Omega(A):=|S^-\cap U_{\bar A}|+\eta$.

\begin{lemma}\label{lem:omega-refined}
For every normalized violating set $A$,
$\Omega(A) \le m - 1 - \xi$.
\end{lemma}

\begin{proof}
Using \eqref{eq:TminusP} and \eqref{eq:xieta},
\[
\begin{aligned}
    \Omega(A)
    &=
    m-T+\eta\\
    &=
    m-P-r+\eta\\
    &\le
    m-P-r+(r-1-\xi)\\
    &=
    m-P-1-\xi\\
    &\le
    m-1-\xi.
\end{aligned}
\]
\end{proof}

For $y\in\bar A$, define $\deg_A(y):=|N_{Q_{n-4}}(y)\cap A|$, and for $x\in A$, define $\deg_{\bar A}(x):=|N_{Q_{n-4}}(x)\cap\bar A|$. Also let $c(A):=e_{Q_{n-4}}(A,\bar A)$. By Lemma \ref{lem:edge-boundary}, $c(A)\ge a(n-4-\log_2 a)$.

\begin{lemma}\label{lem:refined-secondmoment}
Every normalized violating set satisfies
\begin{equation}
m-1
\ge
\xi+
\frac{
\left[
a\left(\frac{11}{2}(n-4)-8\log_2a\right)
+\frac{r(n-4)}{2}
-\xi(n-4)
\right]_+^2
}{
8a(n-4+2a)
}.
\label{eq:refinedF}
\end{equation}
\end{lemma}

\begin{proof}
For $x\in A$, put $u_x:=|S^+\cap V(Q_x)|+|C\cap V^+(Q_x)|$, and for $y\in\bar A$, put
$v_y:=|S^-\cap V(Q_y)|+|C\cap V^-(Q_y)|$.
Each crossing edge $xy$, with $x\in A$ and $y\in\bar A$, corresponds to eight short edges  from $V^+(Q_x)$ to $V^-(Q_y)$. Since every such edge must either have an endpoint in $S$ or be covered by $C$, it follows that $u_x + v_y \ge 8$. Summing over all crossing edges gives
\[
    \sum_{x\in A}u_x\deg_{\bar A}(x)
    +
    \sum_{y\in\bar A}v_y\deg_A(y)
    \ge
    8c(A).
\]
Since
\[
    \sum_{x\in A}u_x=\sum_{x\in A} \vert S^+ \cap V(Q_x)\vert + \sum_{x\in A} \vert C \cap V^+(Q_x)\vert=P+\xi,
\]
and the degree of any vertex in $Q_{n-4}$ is exactly $n-4$,
\begin{equation}
\begin{aligned}
    \Lambda
    &:=
    \sum_{y\in\bar A}v_y\deg_A(y)\\
    &\ge
    8c(A)-(n-4)(P+\xi)\\
    &\ge
    8a(n-4-\log_2a)
    -
    (n-4)\left(\frac{5a-r}{2}+\xi\right)\\
    &=
    a\left(\frac{11}{2}(n-4)-8\log_2a\right)
    +\frac{r(n-4)}{2}
    -\xi(n-4).
\end{aligned}
\label{eq:Lambda-lower}
\end{equation}
In particular,
\begin{equation}
    \Lambda
    \ge
    \left[
    a\left(\frac{11}{2}(n-4)-8\log_2a\right)
    +\frac{r(n-4)}{2}
    -\xi(n-4)
    \right]_+.
\label{eq:Lambda-positive}
\end{equation}

Any two distinct vertices of $A$ have at most two common neighbors in $Q_{n-4}$. Therefore
\[
\begin{aligned}
    \sum_{y\in\bar A}\deg_A(y)^2
    &=
    \sum_{y\in\bar A}\deg_A(y)
    +
    2\sum_{y\in\bar A}\binom{\deg_A(y)}2\\
    &\le
    a(n-4)+2a(a-1)\\
    &<
    a(n-4+2a).
\end{aligned}
\]
Moreover,
\[
    0\le v_y\le8,
    \qquad
    \sum_{y\in\bar A}v_y=\Omega(A).
\]
By Cauchy--Schwarz,
\begin{equation}
\begin{aligned}
    \Lambda^2
    &\le
    \left(\sum_{y\in\bar A}v_y\right)
    \left(\sum_{y\in\bar A}v_y\deg_A(y)^2\right)\\
    &\le
    8a(n-4+2a)\Omega(A).
\end{aligned}
\label{eq:Lambda-upper}
\end{equation}
Combining
\eqref{eq:Lambda-positive},
\eqref{eq:Lambda-upper},
and Lemma~\ref{lem:omega-refined} yields
\[
    m-1-\xi
    \ge
    \frac{
    \left[
    a\left(\frac{11}{2}(n-4)-8\log_2a\right)
    +\frac{r(n-4)}{2}
    -\xi(n-4)
    \right]_+^2
    }{
    8a(n-4+2a)
    },
\]
which is exactly \eqref{eq:refinedF}.
\end{proof}

A useful consequence will be used in the analytic argument for large $n$.  Define
\[
    F_n(a)
    :=
    \frac{
        a\left(3(n-4)-8\log_2a\right)^2
    }{
        8(n-4+2a)
    }.
\]

\begin{lemma}
\label{lem:coarse-secondmoment}
If $3(n-4)-8\log_2a>0$, then every normalized violating set satisfies
$\Omega(A)>F_n(a)$.
\end{lemma}

\begin{proof}
Since $\xi\le r-1$ and $r\le5a$,
the right-hand side of \eqref{eq:Lambda-lower} is at least
\[
\begin{aligned}
&
a\left(\frac{11}{2}(n-4)-8\log_2a\right)
+\frac{r(n-4)}{2}
-(n-4)(r-1)\\
&\qquad=
a\left(\frac{11}{2}(n-4)-8\log_2a\right)
-\frac{r(n-4)}{2}
+(n-4)\\
&\qquad\ge
a[3(n-4)-8\log_2a]+(n-4).
\end{aligned}
\]
Thus, whenever $3(n-4)-8\log_2a>0$, it follows that $\Lambda>a(3(n-4)-8\log_2a)$. Now \eqref{eq:Lambda-upper} gives
\[
    \Omega(A)
    >
    \frac{
        a(3(n-4)-8\log_2a)^2
    }{
        8(n-4+2a)
    }
    =
    F_n(a).
\]
\end{proof}

\begin{lemma}\label{lem:F-endpoints}
The function $F_n(a)$ is either monotone or first increasing and then decreasing when $3(n-4)-8\log_2a>0$. Consequently, the minimum of $F_n(a)$ on any closed interval within this range is attained at an endpoint.
\end{lemma}

\begin{proof}
Set $g(a) := 3(n-4) - 8\log_2 a$. Whenever $g(a) > 0$, taking the logarithmic derivative of $F_n(a)$ gives
\[
    \frac{d}{da}\log F_n(a)
    =
    \frac{1}{a}
    -
    \frac{16}{a\ln 2\,g(a)}
    -
    \frac{2}{n-4+2a}.
\]
Combining the first and third terms, we have
\[
    \frac{1}{a} - \frac{2}{n-4+2a} = \frac{n-4}{a(n-4+2a)}.
\]
Multiplying $\frac{d}{da}\log F_n(a)$ by $a > 0$ yields
\[
    \phi(a) := \frac{n-4}{n-4+2a} - \frac{16}{\ln 2\,g(a)}.
\]
As $a$ increases, the first term $\frac{n-4}{n-4+2a}$ is strictly decreasing, while $g(a)$ is strictly decreasing, making the subtracted term $\frac{16}{\ln 2\,g(a)}$ strictly increasing. Thus, $\phi(a)$ is strictly decreasing on this domain, meaning that $\frac{d}{da}\log F_n(a)$ can change sign at most once, and only from positive to negative. 

It follows that $F_n(a)$ is either monotone or strictly increasing and then decreasing. In either case, the minimum of $F_n(a)$ on any closed interval is necessarily attained at one of its endpoints.
\end{proof}

\subsection{Fiber selection for small cuts}

For each $z \in \{0,1\}^D$, call the subcube of $Q_n$ induced by the vertices whose coordinates on $D$ equal $z$ a \emph{fiber} (note that every $D$-external edge lies inside a single fiber). Suppose $A$ is a normalized violating set. For every $x\in A$ with $\alpha_x>0$, choose an integer $s_x$ satisfying $0\le s_x\le\alpha_x$ so that $\sum_{x\in A}s_x=r$. Such a choice exists because
\[
    \sum_{x\in A}\alpha_x-\sum_{x\in A}\beta_x=r.
\]
Ignoring the subcubes $Q_x$ with $s_x = 0$, enumerate the remaining positive values of $s_x$ as $s_1, \dots, s_b$, where $1 \le s_i \le 5$, $\sum_{i=1}^b s_i = r$, and $b \le a$. By the proof of Lemma~\ref{lem:safeports}, the subcube $Q_{x_i}$ corresponding to $s_i$ satisfies $|V^+(Q_{x_i}) \setminus W| \ge \alpha_{x_i} + 3 \ge s_i + 3$. For each vertex $v \in V(Q_n)$, write $v|_D \in \{0,1\}^D$ for the vector of its coordinates on $D$, and set $L_i := \{v|_D : v \in V^+(Q_{x_i}) \setminus W\}$. Since all vertices of $Q_{x_i}$ agree on $[n] \setminus D$, we have $|L_i| = |V^+(Q_{x_i}) \setminus W| \ge s_i + 3$.

\begin{lemma}\label{lem:fiber-selection}
Write $\mathbf s := (s_1, \dots, s_b)$. One can select $s_i$ distinct vectors from each list $L_i$ ($1 \le i \le b$) so that every $z \in \{0,1\}^D$ is selected at most
\begin{equation}
    K(\mathbf s) := \max_{1 \le t \le 5} \left\lceil \frac{\sum_{i=1}^b \min\{s_i, t\}}{t+3} \right\rceil
\label{eq:K-vector}
\end{equation}
times. In particular,
\begin{equation}
    K(\mathbf s) \le K(a,r) := \max_{1 \le t \le 5} \left\lceil \frac{\min\{r,at\}}{t+3} \right\rceil \le \left\lceil \frac{5a}{8} \right\rceil.
\label{eq:K-ar}
\end{equation}
\end{lemma}

\begin{figure}[t]
\centering
\begin{tikzpicture}[
    >=Stealth,
    scale=0.95,
    transform shape,
    font=\small,
    term/.style={circle, draw=black, fill=black!12, thick, minimum size=6.2mm, inner sep=0pt},
    idx/.style={rectangle, rounded corners=2pt, draw=black, fill=white, thick, minimum size=6mm, inner sep=1.5pt},
    vec/.style={circle, draw=black, fill=black!75, thick, minimum size=4.2mm, inner sep=0pt},
    termarc/.style={->, draw=black!80, line width=0.75pt},
    midarc/.style={->, draw=black, line width=0.75pt},
    sinkarc/.style={->, draw=black!80, line width=0.75pt}
]

\node[term, label={above:{\scriptsize source}}] (src) at (0, 0) {};
\node[term, label={above:{\scriptsize sink}}] (snk) at (11.6, 0) {};

\node[idx] (i1) at (2.8,  1.65) {$1$};
\node[idx] (i2) at (2.8,  0.35) {$2$};
\node[font=\small] (idots) at (2.8, -0.60) {$\vdots$};
\node[idx] (ib) at (2.8, -1.60) {$b$};

\node[vec, label={[xshift=0pt,yshift=1pt]above:{\scriptsize $z_1$}}] (z1) at (8.2,  1.95) {};
\node[vec, label={[xshift=0pt,yshift=1pt]above:{\scriptsize $z_2$}}] (z2) at (8.2,  0.80) {};
\node[vec, label={[xshift=0pt,yshift=-1pt]below:{\scriptsize $z_3$}}] (z3) at (8.2, -0.35) {};
\node[font=\small] (zdots) at (8.2, -1.12) {$\vdots$};
\node[vec, label={[xshift=0pt,yshift=-1pt]below:{\scriptsize $z_{16}$}}] (z4) at (8.2, -1.90) {};

\draw[termarc] (src) -- node[above, sloped, font=\scriptsize, inner sep=2pt] {$s_1$} (i1);
\draw[termarc] (src) -- node[above, sloped, font=\scriptsize, inner sep=1.5pt] {$s_2$} (i2);
\draw[termarc] (src) -- node[below, sloped, font=\scriptsize, inner sep=2pt] {$s_b$} (ib);

\draw[midarc] (i1) -- (z1);
\draw[midarc] (i1) -- (z2);
\draw[midarc] (i1) -- (z3);

\draw[midarc] (i2) -- (z1);
\draw[midarc] (i2) -- (z2);
\draw[midarc] (i2) -- (z4);

\draw[midarc] (ib) -- (z2);
\draw[midarc] (ib) -- (z3);
\draw[midarc] (ib) -- (z4);

\draw[sinkarc] (z1) -- node[above, sloped, font=\scriptsize, inner sep=2pt] {$K(\mathbf{s})$} (snk);
\draw[sinkarc] (z2) -- node[above, sloped, font=\scriptsize, inner sep=1.5pt] {$K(\mathbf{s})$} (snk);
\draw[sinkarc] (z3) -- node[below, sloped, font=\scriptsize, inner sep=1.5pt] {$K(\mathbf{s})$} (snk);
\draw[sinkarc] (z4) -- node[below, sloped, font=\scriptsize, inner sep=2pt] {$K(\mathbf{s})$} (snk);

\begin{scope}[on background layer]
    \node[draw=black!45, rounded corners=5pt, dotted, thick,
          fit=(i1)(ib), inner xsep=9pt, inner ysep=10pt] (Lbox) {};
    \node[above=3pt of Lbox.north, font=\small] {$\{1, \dots, b\}$};

    \node[draw=black!45, rounded corners=5pt, dashed, fill=black!3,
          fit=(z1)(z4), inner xsep=12pt, inner ysep=12pt] (Dbox) {};
    \node[above=3pt of Dbox.north, font=\small] {$\{0,1\}^D$};

    \node[font=\scriptsize, text=black!80] at (5.5, 2.38) {arcs $i\rightarrow z$ whenever $z\in L_i$};
\end{scope}

\end{tikzpicture}
\caption{The flow network in the proof of Lemma~\ref{lem:fiber-selection}.}
\label{fig:fiber-network}
\end{figure}
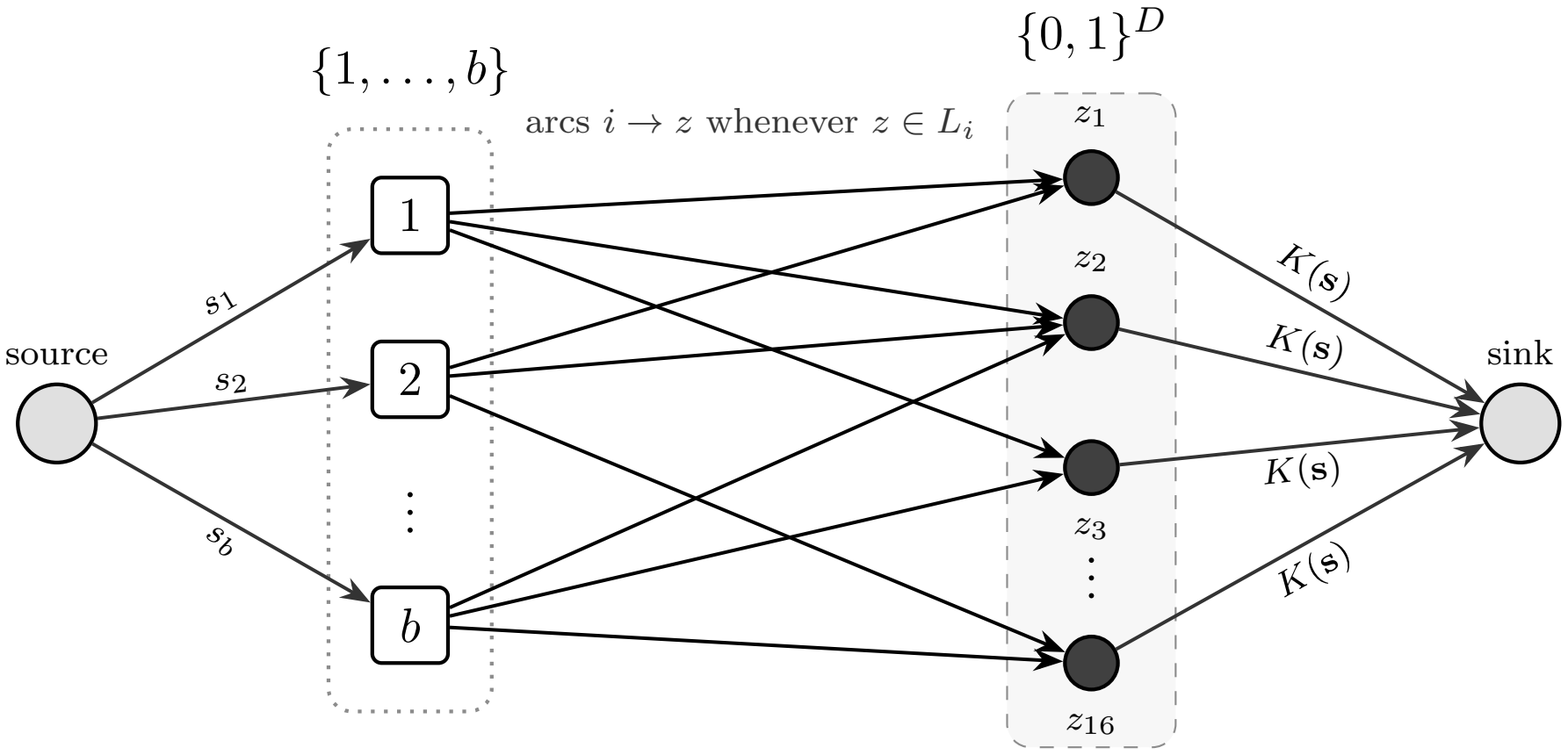

\begin{proof}
Construct a flow network (see Fig. \ref{fig:fiber-network}) with a source connected to each $i \in \{1, \dots, b\}$ by an arc of capacity $s_i$, an arc of capacity $1$ from $i$ to every vector in $L_i$, and an arc of capacity $K(\mathbf s)$ from every vector in $\{0,1\}^D$ to a sink. By integrality, the desired selection exists if and only if this network admits a flow of value $r$.

Let $(U, \bar U)$ be any source-sink cut of this network with the source in $U$ and the sink in $\bar U$, and set $Z := U \cap \{0,1\}^D$. For each $i \in \{1, \dots, b\}$, if $i \in \bar U$, then the source-to-$i$ arc crosses the cut with capacity $s_i$, whereas if $i \in U$, then the arcs from $i$ to $L_i \setminus Z$ cross the cut with total capacity $|L_i \setminus Z|$. In addition, the arcs from $Z$ to the sink contribute $K(\mathbf s)|Z|$. Hence the capacity of $(U, \bar U)$ is at least
\[
    \sum_{i=1}^b \min\bigl\{s_i, |L_i \setminus Z|\bigr\} + K(\mathbf s)|Z|.
\]
Since the trivial cut separating the source from all other vertices has capacity $\sum_{i=1}^b s_i = r$, the max-flow min-cut theorem implies that a flow of value $r$ exists if this lower bound is at least $r$ for every $Z \subseteq \{0,1\}^D$. Using $\sum_{i=1}^b s_i = r$ and the identity $s_i - \min\{s_i, |L_i \setminus Z|\} = [s_i - |L_i \setminus Z|]_+$, it follows that this condition is equivalent to
\begin{equation}
    \sum_{i=1}^b \bigl[s_i - |L_i \setminus Z|\bigr]_+ \le K(\mathbf s)|Z|.
\label{eq:fiber-cut}
\end{equation}

Put $k := |Z|$. If $k \le 3$, then $|L_i \setminus Z| \ge |L_i| - k \ge s_i$ for every $i$, so the left-hand side of \eqref{eq:fiber-cut} is zero. If $4 \le k \le 8$, set $t := k - 3$, so $1 \le t \le 5$ and $|L_i \setminus Z| \ge s_i + 3 - k = s_i - t$. Hence $[s_i - |L_i \setminus Z|]_+ \le \min\{s_i, t\}$, and \eqref{eq:fiber-cut} follows directly from \eqref{eq:K-vector}. Finally, if $k \ge 9$, then the left-hand side of \eqref{eq:fiber-cut} is at most $\sum_{i=1}^b s_i = r$. Since $s_i\le 5$ for all $i$, taking $t=5$ in \eqref{eq:K-vector} gives $8K(\mathbf s)\ge r$. Hence, for $k\ge 9$, $K(\mathbf s)|Z|=kK(\mathbf s)\ge 8K(\mathbf s)\ge r$. Therefore \eqref{eq:fiber-cut} holds in all cases, proving the first assertion.

To prove \eqref{eq:K-ar}, since $\sum_{i=1}^b s_i = r$ and $b \le a$, we have
\[
    \sum_{i=1}^b \min\{s_i, t\} \le \min\{r, at\}
\]
for every $1 \le t \le 5$, which gives $K(\mathbf s) \le K(a,r)$. Moreover,
\[
    \frac{\min\{r,at\}}{t+3} \le \frac{at}{t+3} \le \frac{5a}{8} \qquad (1 \le t \le 5),
\]
and \eqref{eq:K-ar} follows.
\end{proof}

\begin{lemma}\label{lem:port-degree}
Let $x \in A$ and $v \in V^+(Q_x) \setminus W$, and let $h_x(v) := |N_{Q_x}(v) \cap S^-|$ be the number of neighbors of $v$ in $S^-$ lying inside $Q_x$. Then
\begin{equation}
    d_{G_A}(v) > \frac{n}{6} - a - 3 + h_x(v).
\label{eq:port-degree}
\end{equation}
In particular, if $h_x(v) \ge j$ for an integer $j$, then
\begin{equation}
    d_{G_A}(v) \ge \left\lfloor \frac{n}{6} \right\rfloor - a - 2 + j.
\label{eq:port-degree-integer}
\end{equation}
\end{lemma}

\begin{proof}
Since $v\notin H^+$,
\[
    |N(v)\cap S^-|<\frac{5n}{6}.
\]
Of these occupied neighbors, exactly $h_x(v)$ lie inside $Q_x$.
Hence $v$ has more than
\[
    (n-4)-\left(\frac{5n}{6}-h_x(v)\right)
    =
    \frac n6-4+h_x(v)
\]
free $D$-external neighbors. Since at most $a-1$ of these neighbors lie in the subcubes $Q_{x'}$ with $x' \in A \setminus \{x\}$ (at most one in each), the remaining ones belong to $Y_{\bar A}$, which yields \eqref{eq:port-degree}. As the degree is an integer, \eqref{eq:port-degree-integer} follows immediately. 
\end{proof}

To match the vertices selected in each fiber inside $G_A$, we use the following consequence of Hall's theorem together with the fact that any two distinct vertices in a hypercube share at most two common neighbors.

\begin{lemma}\label{lem:refined-hall}
Let $G$ be a bipartite graph with bipartition $(X, Y)$ such that $|X| = k \ge 1$. Suppose every vertex of $X$ has degree at least $d$ ($d\geq 1$), and every two distinct vertices of $X$ have at most two common neighbors. If $kd^2>(k-1)\bigl(d+2(k-1)\bigr)$, then $G$ has a matching saturating $X$.
\end{lemma}

\begin{proof}
Let $\emptyset\neq Z\subseteq X$, with $|Z|=j$, and put $t:=|N(Z)|$. For $y\in N(Z)$, let $c_y:=|N(y)\cap Z|$, and put
\[
    I:=\sum_{y\in N(Z)}c_y.
\]
Then $I\ge jd$. Since every pair of vertices of $Z$ has at most two common neighbors,
\[
    \sum_{y\in N(Z)}\binom{c_y}{2}
    \le
    2\binom j2
    =
    j(j-1).
\]
Therefore
\[
    \sum_yc_y^2
    \le
    I+2j(j-1).
\]
Cauchy--Schwarz gives $I^2\le t\bigl(I+2j(j-1)\bigr)$. Since $u^2/(u + 2j(j-1))$ is increasing for $u > 0$ and $I \ge jd > 0$, we have
\[
    t \ge \frac{I^2}{I + 2j(j-1)} \ge \frac{(jd)^2}{jd + 2j(j-1)} = \frac{jd^2}{d + 2(j-1)}.
\]
It suffices to show that the right-hand side is greater than $j-1$. Define
\[
    \psi(j)
    :=
    jd^2-(j-1)\bigl(d+2(j-1)\bigr).
\]
As a function of the real variable $j$, $\psi$ is concave. Moreover, $\psi(1)=d^2>0$ and, by hypothesis, $\psi(k)>0$. Hence $\psi(j)>0$ $(1\le j\le k)$. Thus $t > j - 1$, and since $t$ is an integer, we have $|N(Z)| = t \ge j$. Since $Z \subseteq X$ is an arbitrary nonempty subset, Hall's theorem yields a matching saturating $X$.
\end{proof}

In the boundary case $d = 2$ and $k = 3$, the inequality in Lemma~\ref{lem:refined-hall} holds with equality ($3 \cdot 2^2 = 2(2+4) = 12$). For subgraphs of a hypercube, a matching saturating $X$ still exists.

\begin{lemma}\label{lem:hall-equality}
Let $G$ be a subgraph of a hypercube with bipartition $(X, Y)$ such that $|X| = 3$ and every vertex of $X$ has degree at least $2$ in $G$. Then $G$ has a matching saturating $X$.
\end{lemma}

\begin{proof}
Obviously, each nonempty subset of $X$ of size at most $2$ has at least $2$ neighbors in $Y$. If Hall's condition failed for $X$, then $|N(X)| = 2$, so all three vertices of $X$ would be common neighbors of the two vertices in $N(X)$, which is impossible in a hypercube.
\end{proof}

When $r$ is close to its maximum possible value $5a$, almost every subcube $Q_x$ with $x \in A$ contains five vertices of $S^-$ and none of $S^+$, which allows us to select vertices with larger values of $h_x(v)$ and thereby gain additional degree in $G_A$ via Lemma~\ref{lem:port-degree}.

\begin{lemma}\label{lem:extreme-fiber}
Assume $a \ge 3$.
\begin{enumerate}[label=(\roman*)]
    \item If $r \ge 5a - 2$, then one can choose $r$ vertices from $\bigcup_{x \in A} \bigl(V^+(Q_x) \setminus W\bigr)$ (at most $\alpha_x$ from each $Q_x$) so that every chosen vertex $v \in V^+(Q_x) \setminus W$ satisfies $h_x(v) \ge 1$, and every fiber contains at most $\lceil r/8 \rceil$ chosen vertices.

    \item If $r = 5a$, then one can choose $5$ vertices from $V^+(Q_x) \setminus W$ for each $x \in A$ so that every chosen vertex $v \in V^+(Q_x) \setminus W$ satisfies $h_x(v) \ge 2$, and every fiber contains at most $\lceil 5a/7 \rceil$ chosen vertices.
\end{enumerate}
\end{lemma}

\begin{proof}
Since $r = T - P = \sum_{x \in A} \bigl(p^-(Q_x) - p^+(Q_x)\bigr)$, we have
\begin{equation}\label{eq:extreme-eps}
    5a - r = \sum_{x \in A} \bigl(5 - (p^-(Q_x) - p^+(Q_x))\bigr) = \sum_{x \in A} \bigl(5 - (p^+(Q_x) + p^-(Q_x)) + 2p^+(Q_x)\bigr).
\end{equation}
Every summand is nonnegative because $p^+(Q_x) + p^-(Q_x) \le 5$.

For (i), suppose $r \ge 5a - 2$. Then the left-hand side of \eqref{eq:extreme-eps} is at most $2$, so for each $x \in A$ the pair $\bigl(p^+(Q_x), p^-(Q_x)\bigr)$ must be one of $(0,5)$, $(0,4)$, $(0,3)$, and $(1,4)$. More precisely, since the contribution $5 - (p^-(Q_x) - p^+(Q_x))$ equals $0, 1, 2, 2$ for the pairs $(0,5), (0,4), (0,3), (1,4)$, respectively, the subcubes $Q_x$ with $(p^+(Q_x), p^-(Q_x)) \ne (0,5)$ must be as follows:
\begin{equation}
\begin{array}{c|l}
5a - r & \text{pairs } (p^+(Q_x), p^-(Q_x)) \ne (0,5) \\
\hline
0 & \text{none} \\
1 & \text{one } (0,4) \\
2 & \text{one } (0,3),\ \text{two } (0,4),\ \text{or one } (1,4)
\end{array}
\label{eq:extreme-configs}
\end{equation}

For a positive vertex $v\in V^+(Q_x)$, recall that $h_x(v) = |N_{Q_x}(v) \cap S^-|$. If $(p^+(Q_x), p^-(Q_x)) = (0,5)$, then every one of its eight positive vertices satisfies $h_x(v) \ge 1$. Otherwise, its four negative neighbors in $Q_x$ would all lie among the three vertices of $V^-(Q_x) \setminus S^-$, which is impossible.
Moreover, at most one positive vertex can have $h_x(v)=1$, because two such vertices would both be adjacent to all three vertices of $V^-(Q_x) \setminus S^-$, contradicting the fact that two same-parity vertices have at most two common neighbors. Thus all eight positive vertices have $h_x(v)\ge1$, and at least seven have $h_x(v)\ge2$.

If $(p^+(Q_x), p^-(Q_x)) = (0,4)$, then at most one positive vertex of $Q_x$ satisfies $h_x(v) = 0$. Otherwise, two distinct positive vertices would both have all four of their neighbors in $Q_x$ equal to $V^-(Q_x) \setminus S^-$, and hence would share four common neighbors, impossible in a hypercube. Since $|S \cap V(Q_x)| = 4$ and $|W \cap V(Q_x)| \le 5$, at most one vertex of $Q_x$ lies in $W \setminus S$, and in particular at most one positive vertex lies in $W$. Therefore at least $8 - 1 - 1 = 6$ vertices in $V^+(Q_x) \setminus W$ satisfy $h_x(v) \ge 1$.

If $(p^+(Q_x), p^-(Q_x)) = (0,3)$, suppose two distinct positive vertices $u, v \in V^+(Q_x)$ satisfy $h_x(u) = h_x(v) = 0$. Then $N_{Q_x}(u)$ and $N_{Q_x}(v)$ are both $4$-element subsets of the $5$-element set $V^-(Q_x) \setminus S^-$, so $|N_{Q_x}(u) \cap N_{Q_x}(v)| \ge 4 + 4 - 5 = 3$, impossible in a hypercube. Thus at most one positive vertex of $Q_x$ satisfies $h_x(v) = 0$. Since $|S \cap V(Q_x)| = 3$ and $|W \cap V(Q_x)| \le 5$, at most two vertices of $Q_x$ lie in $W \setminus S$, and in particular at most two positive vertices lie in $W$. Consequently, at least $8 - 1 - 2 = 5$ vertices in $V^+(Q_x) \setminus W$ satisfy $h_x(v) \ge 1$.

Finally, if $(p^+(Q_x), p^-(Q_x)) = (1,4)$, then $|V^-(Q_x) \setminus S^-| = 4$, so by the same argument as in the case $(0,4)$ at most one positive vertex of $Q_x$ satisfies $h_x(v) = 0$. Since $|S \cap V(Q_x)| = 5$ and $|W \cap V(Q_x)| \le 5$, we have $W \cap V(Q_x) = S \cap V(Q_x)$, which contains exactly one positive vertex. Among the remaining seven positive vertices of $Q_x$, at most one satisfies $h_x(v) = 0$, so at least $7 - 1 = 6$ vertices in $V^+(Q_x) \setminus W$ satisfy $h_x(v) \ge 1$.

Thus, for each subcube $Q_x$ ($x \in A$), the pair $(s_x, \ell_x)$ consisting of its required number of selected vertices $s_x:= \alpha_x = p^-(Q_x) - p^+(Q_x)$ and the corresponding lower bound $\ell_x$ on the number of vertices in $V^+(Q_x) \setminus W$ with $h_x(v) \ge 1$ belongs to $\{(5,8), (4,6), (3,5), (3,6)\}$. 

For each $x \in A$, let $L_x^* := \{v|_D : v \in V^+(Q_x) \setminus W,\ h_x(v) \ge 1\}$, so $|L_x^*| \ge \ell_x$. For any subset $Z \subseteq \{0,1\}^D$ of size $k$, we have $|L_x^* \setminus Z| \ge [\ell_x - k]_+$, and hence the corresponding term in the cut condition \eqref{eq:fiber-cut} satisfies
$\bigl[s_x - |L_x^* \setminus Z|\bigr]_+ \le g_{s_x,\ell_x}(k)$, where $g_{s,\ell}(k) := \bigl[s - [\ell - k]_+\bigr]_+$. For $k = 0, \dots, 8$, the values of $g_{s,\ell}(k)$ are given by
\[
\begin{array}{c|ccccccccc}
(s,\ell)\backslash k & 0 & 1 & 2 & 3 & 4 & 5 & 6 & 7 & 8 \\
\hline
(5,8) & 0 & 0 & 0 & 0 & 1 & 2 & 3 & 4 & 5 \\
(4,6) & 0 & 0 & 0 & 1 & 2 & 3 & 4 & 4 & 4 \\
(3,5) & 0 & 0 & 0 & 1 & 2 & 3 & 3 & 3 & 3 \\
(3,6) & 0 & 0 & 0 & 0 & 1 & 2 & 3 & 3 & 3
\end{array}
\]

Set $K := \lceil r/8 \rceil$. To apply the same flow-network argument as in the proof of Lemma~\ref{lem:fiber-selection} with sink capacity $K$, it suffices to verify that for every $k \in \{0, \dots, 16\}$ and every configuration in \eqref{eq:extreme-configs}, the sum $\sum_{x \in A} g_{s_x,\ell_x}(k)$ is at most $kK$.

If $5a - r = 0$, then every $x \in A$ has $(s, \ell) = (5,8)$, so the sum $\sum_{x \in A} g_{s_x, \ell_x}(k)$ for $k = 0, \dots, 8$ equals $0,\ 0,\ 0,\ 0,\ a,\ 2a,\ 3a,\ 4a,\ 5a$. Since $K = \lceil 5a/8 \rceil \ge 5a/8$, the values $0$ (for $k \le 3$) clearly satisfy $0 \le kK$. For $4 \le k \le 8$, the sum equals $(k - 3)a$, and since $k - 3 \le 5k/8$, we obtain $(k - 3)a\le kK$. For $k \ge 9$, the sum remains $5a = r \le 8K < kK$.

If $5a - r = 1$, then $a - 1$ subcubes have $(s, \ell) = (5,8)$ and one subcube has $(s, \ell) = (4,6)$. For $k = 0, \dots, 8$, the sum $\sum_{x \in A} g_{s_x, \ell_x}(k) = (a - 1)g_{5,8}(k) + g_{4,6}(k)$ equals
\begin{equation}
    0,\ 0,\ 0,\ 1,\ a+1,\ 2a+1,\ 3a+1,\ 4a,\ 5a-1.
\label{eq:forced-total-1}
\end{equation}
Here $K = \lceil (5a - 1)/8 \rceil \ge (5a - 1)/8$. For $k \in \{0, 1, 2\}$, the sum is $0 \le kK$. For $k = 3, \dots, 7$, we have
\[
\begin{aligned}
    1 &\le \frac{3(5a-1)}{8}, &
    a + 1 &\le \frac{4(5a-1)}{8}, &
    2a + 1 &\le \frac{5(5a-1)}{8}, \\
    3a + 1 &\le \frac{6(5a-1)}{8}, &
    4a &\le \frac{7(5a-1)}{8},
\end{aligned}
\]
each of which holds for all $a \ge 3$, so the corresponding entries of \eqref{eq:forced-total-1} are at most $kK$. For $k \ge 8$, the sum remains $5a - 1 = r \le 8K \le kK$.

Finally, suppose $5a - r = 2$. Comparing the three cases in \eqref{eq:extreme-configs}, we have $g_{5,8}(k) + g_{3,5}(k) \le 2g_{4,6}(k)$ and $g_{5,8}(k) + g_{3,6}(k) \le 2g_{4,6}(k)$ for every $k \in \{0, \dots, 8\}$. Hence the sum $\sum_{x \in A} g_{s_x, \ell_x}(k)$ is maximized when two subcubes have $(s, \ell) = (4,6)$ and the remaining $a - 2$ have $(s, \ell) = (5,8)$, yielding
\begin{equation}
    0,\ 0,\ 0,\ 2,\ a+2,\ 2a+2,\ 3a+2,\ 4a,\ 5a-2
\label{eq:forced-total-2}
\end{equation}
for $k = 0, \dots, 8$. Here $K = \lceil (5a - 2)/8 \rceil \ge (5a - 2)/8$. For $k \in \{0, 1, 2\}$, the sum is $0 \le kK$. For $k = 3, 4, 5$, since $a \ge 3$, we have $2 \le 3(5a-2)/8$, $a + 2 \le 4(5a-2)/8$, and $2a + 2 \le 5(5a-2)/8$. For $k = 6, 7$, $3a + 2 \le 6(5a-2)/8$ and  $4a \le 7(5a-2)/8$ hold whenever $a \ge 5$, while for $a = 3$ ($K = 2$) we have $11 \le 12$ and $12 \le 14$, and for $a = 4$ ($K = 3$) we have $14 \le 18$ and $16 \le 21$. For $k = 8$, the entry is $5(a - 2) + 8 =5a - 2 = r \le 8K$. For $k \ge 9$, the sum in all three cases of \eqref{eq:extreme-configs} equals $\sum_{x \in A} s_x = r \le 8K < kK$. Therefore \eqref{eq:fiber-cut} (with $K = \lceil r/8 \rceil$) holds for every $k \in \{0, \dots, 16\}$, which proves (i).

For (ii), suppose $r = 5a$. Then $(p^+(Q_x), p^-(Q_x)) = (0,5)$ for every $x \in A$. As shown above, each subcube $Q_x$ contains at least seven vertices in $V^+(Q_x) \setminus W$ with $h_x(v) \ge 2$. Applying the same flow-network argument to the lists $L_x := \{v|_D : v \in V^+(Q_x) \setminus W,\ h_x(v) \ge 2\}$, each of size at least $7$, with $s_x = 5$ and sink capacity $\lceil 5a/7 \rceil$, it suffices to check that $a g_{5,7}(k) \le k \lceil 5a/7 \rceil$ for every $k \in \{0, \dots, 16\}$.
For $k = 0, \dots, 8$, the values of $g_{5,7}(k)$ are $0,\ 0,\ 0,\ 1,\ 2,\ 3,\ 4,\ 5,\ 5$, and for $k \ge 9$ we have $g_{5,7}(k) = 5$. Thus $g_{5,7}(k)/k \le 5/7$ for every $k \ge 1$, and hence $a g_{5,7}(k) \le 5ak/7 \le k \lceil 5a/7 \rceil$. This proves (ii).
\end{proof}

\subsection{Excluding all violating cuts}

We now exclude every normalized violating set. For the finite range $41 \le n \le 142$, we give an exact arithmetic verification of the preceding inequalities. For $n \ge 143$, we use a uniform analytic argument.

\begin{lemma}\label{lem:finite-cuts}
No normalized violating set exists for $41 \le n \le 142$.
\end{lemma}

\begin{proof}
All inequalities below are verified using exact integer and rational arithmetic, with no floating-point comparisons. The only irrational quantity appearing in the verification is $\log_2 a$ in Lemma~\ref{lem:refined-secondmoment}. To bound it from above by a rational number, for each positive integer $a$ let $k$ be the least integer satisfying $a^{2^8} \le 2^k$, and define
\[
\ell_8(a) := \frac{k}{2^8}.
\]
Taking base-$2$ logarithms gives $\log_2 a \le \ell_8(a)$, certified purely by integer arithmetic.

Fix $n \in \{41, \dots, 142\}$, set $B := b_n = \lfloor n^2/12 + 2n/15 \rfloor$, and suppose for contradiction that $A \subseteq V(Q_q)$ is a normalized violating set for a matching of size $m \le B$, with $a := |A| \le 2^{q-1}$ and $1 \le r \le \min\{5a, B\}$.

For integers $d, k \ge 1$, put $\psi(d, k) := k d^2 - (k - 1)\bigl(d + 2(k - 1)\bigr)$. For a positive integer $j$, put $d(j) := \lfloor n/6 \rfloor - j - 2$ and $K(j) := \lceil 5j/8 \rceil$, and let $a_1(n)$ be the largest integer $1 \le j < B$ such that $d(j) \ge 1$ and either $\psi\bigl(d(j), K(j)\bigr) > 0$ or $\bigl(d(j), K(j)\bigr) = (2, 3)$. Similarly, whenever $3q - 8\ell_8(j) > 0$, define
\[
\widetilde{F}_n(j) := \frac{j\bigl(3q - 8\ell_8(j)\bigr)^2}{8(q + 2j)},
\]
which is obtained from the function $F_n(j)$ (introduced before Lemma~\ref{lem:coarse-secondmoment}) by replacing $\log_2 j$ with $\ell_8(j)$. Exact rational arithmetic verifies that $3q - 8\ell_8(B) > 0$ and $\widetilde{F}_n(B) > B - 1$ for every $n \in \{41, \dots, 142\}$, and we let $a_2(n)$ be the least positive integer $j < B$ such that $\widetilde{F}_n(j) > B - 1$. We consider four cases according to the value of $a$.

\noindent\textbf{Case 1: $1 \le a \le a_1(n)$.}
Write $d_1 := d(a_1(n))$ and $K_1 := K(a_1(n))$. For any $1 \le a \le a_1(n)$ and any integer $1 \le k \le K(a)$, we have $d(a) \ge d_1 \ge 1$ and $1 \le k \le K_1$. For fixed $k \ge 1$, $\psi(d, k)$ is strictly increasing for $d \ge 1$ (its derivative in $d$ is $2kd - (k - 1) \ge k + 1 > 0$). For fixed $d \ge 1$, $\psi(d, k)$ is concave in $k$ with $\psi(d, 1) = d^2 > 0$. Hence, if $\psi(d_1, K_1) > 0$, then $\psi\bigl(d(a), k\bigr) \ge \psi(d_1, k) > 0$ for every $1 \le k \le K(a)$, so Lemma~\ref{lem:refined-hall} applies to every fiber. If instead $(d_1, K_1) = (2, 3)$, then every pair $\bigl(d(a), k\bigr)$ has $d(a) \ge 2$ and $1 \le k \le 3$, which satisfies Lemma~\ref{lem:hall-equality} when $\bigl(d(a), k\bigr) = (2, 3)$ and Lemma~\ref{lem:refined-hall} in all remaining cases (since $\psi(2, 1) = 4$, $\psi(2, 2) = 4$, and $\psi(d, k) \ge \psi(3, k) > 0$ for $d \ge 3$ and $1 \le k \le 3$). Combining this with Lemmas~\ref{lem:fiber-selection} and~\ref{lem:port-degree}, we conclude that no normalized violating set exists with $1 \le a \le a_1(n)$ (verified by one exact check per $n \in \{41, \dots, 142\}$, or $102$ checks in total).

\medskip
\noindent\textbf{Case 2: $a_2(n) \le a < B$.}
Since $\log_2 j \le \log_2 B \le \ell_8(B)$ for every $j \in [a_2(n), B]$, we have $3q - 8\log_2 j > 0$ throughout this interval. Moreover, $\log_2 j \le \ell_8(j)$ implies $F_n(j) \ge \widetilde{F}_n(j)$, so at both endpoints we obtain $F_n\bigl(a_2(n)\bigr) \ge \widetilde{F}_n\bigl(a_2(n)\bigr) > B - 1$ and $F_n(B) \ge \widetilde{F}_n(B) > B - 1$. Across all $n \in \{41, \dots, 142\}$, verifying these endpoint inequalities requires only $204$ exact checks, and the smallest positive margin $\widetilde{F}_n(j) - (B - 1)$ is $6219/60928 > 0$ (attained at $n = 99$, $B = 829$, and $j = 12$). By Lemma~\ref{lem:F-endpoints}, the minimum of $F_n$ on $[a_2(n), B]$ is attained at an endpoint, and therefore $F_n(a) > B - 1 \ge m - 1$ for every $a \in [a_2(n), B]$. This contradicts $\Omega(A) \le m - 1$ (Lemma~\ref{lem:omega-refined}) and $\Omega(A) > F_n(a)$ (Lemma~\ref{lem:coarse-secondmoment}), so no normalized violating set exists with $a_2(n) \le a < B$.

\medskip
\noindent\textbf{Case 3: $a_1(n) < a < a_2(n)$.}
Across all $n \in \{41, \dots, 142\}$, the open interval $\bigl(a_1(n), a_2(n)\bigr)$ contains at most $6$ integers for each $n$ and only $203$ pairs $(n, a)$ in total. For each such pair, put $R := \min\{5a, B\}$.

We first eliminate $r$ from~\eqref{eq:refinedF}. Since $\xi \le r - 1$, we have $r \ge \xi + 1$, and for fixed $n, a, \xi$ the right-hand side of~\eqref{eq:refinedF} is nondecreasing in $r$. Setting $r = \xi + 1$ and replacing $\log_2 a$ by $\ell_8(a)$ yields the sufficient inequality
\begin{equation}\label{eq:r-free-gap}
\xi + \frac{\bigl[a\bigl(\tfrac{11}{2}q - 8\ell_8(a)\bigr) + \tfrac{q}{2}(1 - \xi)\bigr]_+^2}{8a(q + 2a)} > B - 1 \qquad (0 \le \xi \le R - 1),
\end{equation}
which contradicts~\eqref{eq:refinedF} since $m \le B$. Because the left-hand side of~\eqref{eq:r-free-gap} is convex in $\xi$, it suffices to check the endpoints $\xi \in \{0, R - 1\}$ together with the integers adjacent to its stationary point and to the point where the expression inside $[\,\cdot\,]_+$ vanishes. This excludes $170$ of the $203$ pairs (including every pair with $90 \le n \le 142$), with smallest positive margin $365329/199680 > 0$, attained at $n = 57$, $B = 278$, $a = 6$, and $\xi = 29$.

Only $33$ pairs $(n, a)$ remain, all with $41 \le n \le 89$, giving $880$ triples $(n, a, r)$ with $1 \le r \le R$. For each such triple, the verifier checks the following conditions in order:
\begin{enumerate}[label=(\alph*)]
    \item Lemmas~\ref{lem:fiber-selection}, \ref{lem:port-degree}, \ref{lem:refined-hall}, and~\ref{lem:hall-equality} with minimum degree $\lfloor n/6 \rfloor - a - 2$ and at most $K(a, r)$ selected vertices per fiber (from \eqref{eq:K-ar}).
    \item If $a \ge 3$ and $r \ge 5a - 2$, Lemma~\ref{lem:extreme-fiber}(i) with minimum degree $\lfloor n/6 \rfloor - a - 1$ and at most $\lceil r/8 \rceil$ selected vertices per fiber. If $a \ge 3$ and $r = 5a$, Lemma~\ref{lem:extreme-fiber}(ii) with minimum degree $\lfloor n/6 \rfloor - a$ and at most $\lceil 5a/7 \rceil$ selected vertices per fiber. In both cases, Lemma~\ref{lem:hall-equality} is used when $(d, k) = (2, 3)$.
    \item Inequality~\eqref{eq:refinedF} with $\log_2 a$ replaced by $\ell_8(a)$ and $m$ replaced by $B$, checked on $0 \le \xi \le r - 1$ at the endpoints and at the integers adjacent to the stationary point and to the point where the expression inside $[\,\cdot\,]_+$ vanishes.
\end{enumerate}
The $880$ triples are excluded as follows:
\begin{center}
\begin{tabular}{l|r}
exclusion criterion & number of triples \\ \hline
(a) Lemmas~\ref{lem:fiber-selection}--\ref{lem:hall-equality} & $444$ \\
(b) Lemma~\ref{lem:extreme-fiber}(i) & $72$ \\
(b) Lemma~\ref{lem:extreme-fiber}(ii) & $9$ \\
(c) Inequality~\eqref{eq:refinedF} & $355$
\end{tabular}
\end{center}
The smallest positive margin in~(c) is $32881/5760 > 0$, attained at $n = 41$, $B = 145$, $a = 4$, $r = 19$, and $\xi = 18$. Thus no normalized violating set exists with $a_1(n) < a < a_2(n)$.

\medskip
\noindent\textbf{Case 4: $B \le a \le 2^{q-1}$.}
For every $n \in \{41, \dots, 142\}$, the exact integer inequalities $B^8 \le 2^{5q}$ and $8 \cdot 2^{q-1} \ge 3Bq$ hold, which are equivalent to $\log_2 B \le 5q/8$ and $2^{q-1} \ge 3Bq/8$, respectively. The function $h(x) := x(q - \log_2 x)$ is concave on $(0, \infty)$ since $h''(x) = -1/(x \ln 2) < 0$, so its minimum on $[B, 2^{q-1}]$ is attained at an endpoint. At $x = B$ we have $h(B) = B(q - \log_2 B) \ge \frac{3}{8}Bq$, and at $x = 2^{q-1}$ we have $h(2^{q-1}) = 2^{q-1} \ge \frac{3}{8}Bq$. By Lemma~\ref{lem:edge-boundary}, it follows that $c(A) \ge a(q - \log_2 a) = h(a) \ge \frac{3}{8}Bq$ throughout $B \le a \le 2^{q-1}$. Each crossing edge of $Q_q$ between $A$ and $\bar A$ corresponds to $8$ edges from $V^+(U_A)$ to $V^-(U_{\bar A})$, and since $|S| = 2m$ and every vertex has $q$ $D$-external neighbors, at most $2mq$ of these edges are incident with $S$. Since $m \le B$, it follows that $|E(G_A)| \ge 8c(A) - 2mq \ge (3B - 2m)q \ge Bq$. As $\Delta(G_A) \le q$, K\H{o}nig's edge-coloring theorem yields $\nu(G_A) \ge |E(G_A)|/q \ge B \ge m \ge r$, a contradiction. Thus no normalized violating set exists with $B \le a \le 2^{q-1}$.
\end{proof}

%

\begin{lemma}
\label{lem:large-n-cuts}
No normalized violating set exists for $n\ge143$.
\end{lemma}

\begin{proof}
Suppose that $A$ is a normalized violating set, and put $a := |A|$. Since $0 < r = T - P \le T \le m$, we have $m \ge 1$. We divide the proof into three cases.

\medskip
\noindent\textbf{Case 1: $a \le n/9$.}
Choose $r$ vertices from $\bigcup_{x \in A} \bigl(V^+(Q_x) \setminus W\bigr)$ according to Lemma~\ref{lem:fiber-selection}. By~\eqref{eq:K-ar}, every fiber contains at most $K := \lceil 5a/8 \rceil$ chosen vertices, and by Lemma~\ref{lem:port-degree}, every chosen vertex has degree at least $d := \lfloor n/6 \rfloor - a - 2$ in $G_A$.

Assume first that $n \ge 144$. Since $a \le n/9$, we have $d \ge n/18 - 3$ and $2(K - 1) \le 5a/4 \le 5n/36$. Moreover,
\[
\left(\frac{n}{18} - 3\right)\left(\frac{n}{18} - 4\right) - \frac{5n}{36} = \frac{(n - 144)(n - 27)}{324} \ge 0.
\]
Hence $d(d-1)\ge2(K-1)$. For any fiber containing $k$ chosen vertices with $1 \le k \le K$, we have $d^2 \ge d + 2(K - 1) \ge d + 2(k - 1)$, and therefore $k d^2 > (k - 1)\bigl(d + 2(k - 1)\bigr)$. By Lemma~\ref{lem:refined-hall}, the subgraph of $G_A$ induced by each fiber contains a matching saturating all chosen vertices in that fiber. Since distinct fibers are vertex-disjoint, the union of these matchings is a matching in $G_A$ of size $r$, contradicting $\nu(G_A) < r$.

When $n = 143$, we have $a \le 15$, $d \ge \lfloor 143/6 \rfloor - 15 - 2 = 6$, and $K \le \lceil 75/8 \rceil = 10$, so $d(d - 1) \ge 30 > 18 = 2(K - 1)$ and the same argument applies.

\medskip
\noindent\textbf{Case 2: $n/9<a<m$.}
First note that
\begin{equation}
    \log_2m<\frac n6
    \qquad(n\ge143).
\label{eq:logm-n6}
\end{equation}
Indeed, $m<n^2$, while
\[
    2\log_2n<\frac n6
\]
at $n=143$, and the difference between the right-hand side and the left-hand side is increasing thereafter since its derivative $1/6 - 2/(n\ln 2)$ is positive for $n \ge 143$. It follows that
\[
    3q-8\log_2a
    >
    3(n-4)-\frac{4n}{3}
    =
    \frac{5n}{3}-12
    >0
\]
throughout $n/9\le a\le m$. Hence Lemma \ref{lem:coarse-secondmoment} and Lemma \ref{lem:F-endpoints} apply on this interval.

We first estimate the lower endpoint. If $n = 143$, then $\log_2(143/9) < 4$, and therefore
\[
F_{143}\!\left(\frac{143}{9}\right) > \frac{\frac{143}{9}\cdot 385^2}{8\left(139 + \frac{286}{9}\right)} = \frac{143 \cdot 385^2}{8 \cdot 1537}.
\]
A direct calculation gives
\[
    F_{143}\!\left(\frac{143}{9}\right)
    -
    \left(
        \frac{143^2}{12}+\frac{286}{15}
    \right)
    >
    \frac{41613}{61480}
    >0.
\]

Now assume $n\ge144$. Since $\log_2(144/9) = 4 = 144/36$, and
\[
    \frac{d}{dn}
    \left(
        \frac n{36}-\log_2\frac n9
    \right)
    =
    \frac1{36}-\frac1{n\ln2}
    >0
    \qquad(n\ge144),
\]
we have $\log_2(n/9) \le n/36$.
Consequently,
\[
\begin{aligned}
    F_n\!\left(\frac n9\right)
    &\ge
    \frac{
        \frac n9
        \left(\frac{25n}{9}-12\right)^2
    }{
        8\left(\frac{11n}{9}-4\right)
    }.
\end{aligned}
\]
Subtracting the real upper bound $\frac{n^2}{12}+\frac{2n}{15}$ gives
\[
\frac{
    n(155n^2-22032n+73872)
}{
    3240(11n-36)
}
>0
\qquad(n\ge144),
\]
because the numerator is positive at $n=144$ and strictly increasing thereafter. Thus $F_n(n/9)>m-1$.

At the other endpoint $a = m$, we have $3q - 8\log_2 m > \frac{5n}{3} - 12 > 0$. Since $m \le \frac{n^2}{12} + \frac{2n}{15}$, it follows that
\[
\left(\frac{5n}{3} - 12\right)^2 - 8\left(q + 2\left(\frac{n^2}{12} + \frac{2n}{15}\right)\right) = \frac{65n^2 - 2256n + 7920}{45} > 0 \qquad (n \ge 143),
\]
and hence $F_n(m) > m$. By Lemma~\ref{lem:F-endpoints}, we have $F_n(a) > m - 1$ throughout $n/9 < a < m$, which contradicts $\Omega(A) \le m - 1$ (Lemma~\ref{lem:omega-refined}) and $\Omega(A) > F_n(a)$ (Lemma~\ref{lem:coarse-secondmoment}).

\medskip
\noindent\textbf{Case 3: $a \ge m$.}
Since $A$ is normalized, $a \le 2^{q-1}$. As in Case~4 of Lemma \ref{lem:finite-cuts}, the function $h(x) := x(q - \log_2 x)$ is concave on $(0, \infty)$, so its minimum on $[m, 2^{q-1}]$ is attained at an endpoint. By~\eqref{eq:logm-n6}, we have $\log_2 m < n/6 < 5q/8$ for $n \ge 143$, and hence $h(m) \ge \frac{3}{8}mq$. At the other endpoint, since $m \le n^2/8$ and $q \le n$, we have $\frac{3}{8}mq \le 3n^3/64$. The inequality $2^{n-5} \ge 3n^3/64$ holds at $n = 16$ and is preserved thereafter since $(1 + 1/n)^3 < 2$ for $n \ge 16$, so $h(2^{q-1}) = 2^{q-1} \ge \frac{3}{8}mq$. By concavity and Lemma~\ref{lem:edge-boundary}, it follows that $c(A) \ge h(a) \ge \frac{3}{8}mq$.

As in Case~4 of Lemma~\ref{lem:finite-cuts}, we have $|E(G_A)| \ge 8c(A) - 2mq \ge mq$. Since $G_A$ is bipartite with maximum degree at most $q$, K\H{o}nig's edge-coloring theorem yields $\nu(G_A) \ge |E(G_A)|/q \ge m$. As $r = T - P \le T \le m$, we obtain $\nu(G_A) \ge r$, contradicting the assumption that $A$ is a violating set.

All three cases lead to a contradiction.
\end{proof}

\subsection{The \texorpdfstring{$Q_4$}{Q4}-balancing theorem}

Combining the preceding lemmas gives the main result of this section.

\begin{theorem}\label{thm:balancing}
Let $n \ge 41$ and let $M \subseteq E(Q_n)$ be a matching satisfying $|M| \le \lfloor n^2/12 + 2n/15 \rfloor$. Then there exist a set $D\subseteq[n]$ with $|D|=4$ and a matching $F\subseteq E(Q_n)$ such that $V(F)\cap V(M)=\emptyset$, every edge of $F$ has dimension outside $D$, and $V(M\cup F)\cap V(Q)$ is balanced for every $Q\in\mathcal S_D$. Moreover, $|V(M)\cap V(Q)|\le5$ for every $Q\in\mathcal S_D$.
\end{theorem}

\begin{proof}
By Lemma~\ref{lem:q4partition}, there exist a set $D \subseteq [n]$ with $|D| = 4$ and a set $W \supseteq V(M) \cup H$ such that $|W \cap V(Q)| \le 5$ (and hence $|V(M) \cap V(Q)| \le 5$) for every $Q \in \mathcal{S}_D$. Consider the auxiliary network $\mathcal{N}$ associated with $D$ and $M$. By Lemmas~\ref{lem:finite-cuts} and~\ref{lem:large-n-cuts}, no normalized violating set exists for any $n \ge 41$ (for either choice of $V^+(Q_n)$ and $V^-(Q_n)$). By Lemma~\ref{lem:parityreversal}, it follows that inequality~\eqref{eq:cutcond} holds for every subset of $V(Q_{n-4})$. Therefore, by Lemma~\ref{lem:cutcriterion}, the network $\mathcal{N}$ admits an integral flow of value $\Delta$, and by Lemma~\ref{lem:flowequiv} this flow yields a matching $F \subseteq E(Q_n)$ with the required properties.
\end{proof}

\section{A finite transition lemma in \texorpdfstring{$Q_4$}{Q4}}
\label{sec:q4transition}

The balancing theorem from the previous section yields a matching whose endpoint set is balanced in every $Q_4$-subcube $Q \in \mathcal{S}_D$. In the global construction, however, balancedness alone is not sufficient. When cycles in adjacent $Q_4$-subcubes are joined, we must be able to keep suitable non-prescribed short edges in the local Hamilton extensions. This section establishes the required transition property in $Q_4$.

Let $L\subseteq E(K(Q_4))$ be a balanced matching. Denote by $\mathcal H(L)$ the family of all Hamilton cycles $C$ of $K(Q_4)$ such that $L\subseteq E(C)$ and $E(C)\setminus L\subseteq E(Q_4)$. Thus $\mathcal H(L)$ is precisely the family of Hamilton extensions of $L$. By Theorem~\ref{thm:q4local}, $\mathcal H(L)\ne\emptyset$.

Define $\Phi(L):= \bigcup_{C \in \mathcal{H}(L)} \bigl(E(C) \setminus L\bigr)$. Thus a short edge $e$ belongs to $\Phi(L)$ if and only if it occurs as a non-prescribed edge in some Hamilton extension of $L$. Since every $C \in \mathcal{H}(L)$ has $16$ edges while $|L| \le 8$, every $C \in \mathcal{H}(L)$ contains at least eight non-prescribed edges, and in particular $\Phi(L) \ne \emptyset$.

For $e\in\Phi(L)$, define
\[\Gamma_L(e):=\left\{f\in\Phi(L)\setminus\{e\}: \text{there exists }C\in\mathcal H(L)\text{ with }e,f\in E(C)\setminus L\right\}.
\]
 Thus $\Gamma_L(e)$ records the short edges that can occur together with $e$ in a Hamilton extension of $L$.

\begin{definition}
\label{def:short-maximal}
A balanced matching $L \subseteq E(K(Q_4))$ is \emph{short-maximal} if $L \cup \{e\}$ is not a matching for any short edge $e \in E(Q_4) \setminus L$.
\end{definition}

The next lemma allows us to restrict attention to short-maximal balanced matchings, which have only three possible sizes.

\begin{lemma}
\label{lem:short-maximal-completion}
Every balanced matching $L \subseteq E(K(Q_4))$ can be extended to a short-maximal balanced matching $\widehat{L}$ such that $\Phi(\widehat{L}) \subseteq \Phi(L)$. Moreover, $|\widehat{L}| \in \{6, 7, 8\}$.
\end{lemma}

\begin{proof}
Starting from $L$, repeatedly add a short edge joining two currently
uncovered vertices whenever such an edge exists.  Since every short
edge of $Q_4$ joins opposite parity classes, each addition preserves
balancedness.  The process terminates with a short-maximal balanced
matching $\widehat L\supseteq L$.

Let $C\in\mathcal H(\widehat L)$. The edges of $\widehat L\setminus L$ are short, and by the definition of $\mathcal H(\widehat L)$, every edge of $E(C)\setminus\widehat L$ is short.  Hence $E(C) \setminus L = (\widehat{L} \setminus L) \cup (E(C) \setminus \widehat{L}) \subseteq E(Q_4)$, so $C \in \mathcal{H}(L)$. In particular, $E(C)\setminus\widehat L\subseteq E(C)\setminus L$, and therefore $\Phi(\widehat L)\subseteq\Phi(L)$.

It remains to determine the possible size of $\widehat L$. Put $U:=V(Q_4)\setminus V(\widehat L)$. Since both $V(Q_4)$ and $V(\widehat L)$ are balanced, $U$ is balanced. Moreover, short-maximality implies that $U$ is independent in $Q_4$.

We claim that $|U|\le4$. Suppose otherwise.  Since $U$ is balanced, it contains at least three vertices of each parity. Choose three vertices $x_1,x_2,x_3\in U$ of the same parity.  Each has four neighbors in the opposite parity class, and any two of them have at most two common neighbors. Hence $|N(x_1)\cup N(x_2)\cup N(x_3)|\ge12-3\cdot2=6$. Since $U$ is independent, every vertex of $U$ in the opposite parity class lies outside $N(x_1) \cup N(x_2) \cup N(x_3)$, so $U$ contains at most $8 - 6 = 2$ such vertices, a contradiction. Therefore $|U| \le 4$. Because $U$ is balanced, $|U| \in \{0, 2, 4\}$, and hence $|\widehat{L}| = (16 - |U|)/2 \in \{6, 7, 8\}$.
\end{proof}

We now establish the following lemma by an exhaustive computation on $Q_4$.

\begin{lemma}\label{lem:q4transition}
Let $L$ and $L'$ be short-maximal balanced matchings in $K(Q_4)$. Then, for every $e\in\Phi(L)$, we have $\Gamma_L(e)\cap\Phi(L')\ne\emptyset$.
\end{lemma}

\begin{proof}
By Lemma~\ref{lem:short-maximal-completion}, it suffices to consider short-maximal balanced matchings of sizes $6$, $7$, and $8$. For each short-maximal balanced matching $L$ of size $6$, $7$, or $8$, the verifier enumerates all subsets $R \subseteq E(Q_4) \setminus L$ such that $L \cup R$ is connected and
\[
\deg_R(v) =
\begin{cases}
    1, & v \in V(L), \\
    2, & v \notin V(L).
\end{cases}
\]
These sets $R$ are precisely the sets $E(C) \setminus L$ for $C \in \mathcal{H}(L)$. Indeed, if $C \in \mathcal{H}(L)$ and $R = E(C) \setminus L$, then $R$ satisfies the degree conditions above and $L \cup R = C$ is connected. Conversely, if $R$ satisfies these conditions, then $L \cup R$ is a connected $2$-regular spanning subgraph of $K(Q_4)$, hence a Hamilton cycle, and all edges outside $L$ lie in $R \subseteq E(Q_4)$.

From this enumeration the verifier computes $\Phi(L)$ and, for every $e\in\Phi(L)$, the set $\Gamma_L(e)$.  It then checks, for every ordered pair of short-maximal balanced matchings $(L,L')$ and every $e\in\Phi(L)$, that $\Gamma_L(e)\cap\Phi(L')\ne\emptyset$.

The enumeration uses the natural action $\operatorname{Aut}(Q_4)\cong(\mathbb Z_2)^4\rtimes S_4$. For matchings of size $8$, all $15!!=2{,}027{,}025$ perfect matchings of $K(Q_4)$ are enumerated directly.
For matchings of size $7$, the uncovered vertices form a balanced independent two-set. The $32$ such sets form a single orbit, so it suffices to enumerate the $13!!=135{,}135$ matchings on the complement of one representative and then apply all $384$ automorphisms. For matchings of size $6$, the $24$ possible uncovered balanced independent four-sets likewise form one orbit, and the complement of a representative supports $11!!=10{,}395$ matchings. Both orbit claims are verified directly by enumerating the corresponding vertex sets, ensuring that every short-maximal balanced matching of size $6$, $7$, or $8$ is covered.

The resulting lists contain $43{,}625$ distinct sets $\Phi(L)$ and $1{,}680{,}688$ distinct sets $\Gamma_L(e)$. Their intersections are checked exhaustively. The minimum value of $|\Gamma_L(e)\cap\Phi(L')|$ encountered in the exhaustive verification is $1$. 
\end{proof}


\section{Global extension from balanced \texorpdfstring{$Q_4$}{Q4}-subcubes}\label{sec:stitching}

Throughout this section, fix $D\subseteq[n]$ with $|D|=4$, put $\mathcal S=\mathcal S_D$, and let $N$ be a matching in $K(Q_n)$ such that $V(N)\cap V(Q)$ is balanced for every $Q\in\mathcal S$. We show that $N$ is $K(Q_n)$-extendable without requiring the interconnection graph $I(\mathcal S,N)$ to be connected. We begin by showing how to delete all non-root subcubes of a single connected component of $I(\mathcal S,N)$ while keeping the endpoint set balanced in each remaining subcube and keeping their interconnection graph connected.

\begin{lemma}\label{lem:rootedreduction}
Let $\mathcal C$ be a connected component of $I(\mathcal S,N)$ and fix a root subcube $Q_0\in\mathcal C$. The non-root subcubes of $\mathcal C$ can be deleted one by one so that at each step the deleted subcube is a leaf of a spanning tree of the current interconnection graph. When a leaf $R$ is deleted, the current matching edges joining $R$ to the remaining subcubes have an even number of endpoints in the remaining subcubes and can be replaced by an arbitrary perfect matching in $K(Q_n)$ on those endpoints. Throughout the process:
\begin{enumerate}[label=(\roman*)]
    \item the set of covered vertices in every remaining subcube is unchanged;
    \item the set of covered vertices in every remaining subcube is balanced;
    \item the interconnection graph on the remaining subcubes is connected.
\end{enumerate}
In particular, after all non-root subcubes have been deleted, the matching remaining on $Q_0$ is balanced.
\end{lemma}

\begin{proof}
We proceed by induction on the number of remaining subcubes. Before the first deletion, the subcubes form $\mathcal C$, so (i)-(iii) hold by assumption. For the inductive step, suppose that the current interconnection graph contains at least two subcubes and that (i)-(iii) hold for the current matching.

Choose a spanning tree $T$ of the current interconnection graph, and let $R \ne Q_0$ be a leaf of $T$. Let $X_R$ be the set of current matching edges joining $R$ to the remaining subcubes, and let $J_R$ be the set of current matching edges with both endpoints in $R$. By (i), the set of covered vertices in $R$ is still $V(N) \cap V(R)$, which is balanced and hence of even size. Since each edge of $J_R$ covers two vertices of $R$ and each edge of $X_R$ covers one, we have $|X_R| = |V(N) \cap V(R)| - 2|J_R|$, so $|X_R|$ is even.

Consequently, the $|X_R|$ endpoints of $X_R$ lying in the remaining subcubes can be paired arbitrarily by a perfect matching $A_R$ in $K(Q_n)$. Replacing $X_R$ by $A_R$ changes only how these endpoints are paired and does not alter the set of covered vertices in any remaining subcube. Thus (i) continues to hold, and (ii) follows immediately from (i). Moreover, removing $R$ from $T$ leaves a spanning tree on the remaining subcubes, and replacing $X_R$ by $A_R$ removes no edge between remaining subcubes, so the interconnection graph on the remaining subcubes stays connected, establishing (iii). Repeating this step until only $Q_0$ remains completes the proof, and by (ii) the final matching on $Q_0$ is balanced.
\end{proof}

To restore a deleted subcube $R$ from Lemma~\ref{lem:rootedreduction}, let $X_R$ be the matching edges joining $R$ to the remaining subcubes immediately before its deletion, let $J_R$ be the matching edges with both endpoints in $R$ at that stage, and let $A_R$ be the perfect matching introduced on the endpoints of $X_R$ in the remaining subcubes. Given a Hamilton cycle $C'$ on the remaining subcubes containing $A_R$, deleting $A_R$ leaves a union of vertex-disjoint paths covering all vertices of the remaining subcubes, whose endpoints are precisely $V(A_R)$. Let $B_R$ be the perfect matching on the endpoints of $X_R$ in $R$ obtained by joining two vertices $u, u' \in V(R)$ whenever the corresponding edges $uv, u'v' \in X_R$ have $v$ and $v'$ as the two ends of the same path in $C' \setminus A_R$. Then $L_R := J_R \cup B_R$ covers precisely $V(N) \cap V(R)$, and is therefore balanced.

\begin{lemma}\label{lem:controlledsplice}
Let $R$ be a deleted subcube from Lemma~\ref{lem:rootedreduction}, suppose that $C'$ is a Hamilton cycle on the remaining subcubes containing $A_R$, and let $C_R$ be a Hamilton extension of the balanced matching $L_R$ in $K(Q_4)$. Then $R$ can be restored to obtain a Hamilton cycle $C$ on the union of $R$ and the remaining subcubes such that
\begin{enumerate}[label=(\roman*)]
    \item $C$ contains $X_R \cup J_R$;
    \item every edge of $C'\setminus A_R$ remains in $C$;
    \item every edge of $C_R\setminus B_R$ remains in $C$;
    \item every edge of $E(C)\setminus (E(C')\cup X_R\cup J_R)$ is short.
\end{enumerate}
\end{lemma}

\begin{proof}
Delete $A_R$ from $C'$. The resulting vertex-disjoint paths cover all vertices of the remaining subcubes, and by the definition of $B_R$ two vertices $u,u'\in V(R)$ are joined by an edge of $B_R$ if and only if their neighbors along $X_R$ are the two ends of the same path in $C'\setminus A_R$.

Delete $B_R$ from $C_R$ and join the two resulting path systems using
the edges of $X_R$. Every vertex then has degree two. To see that the
result is connected, contract each path of $C'\setminus A_R$ to the
corresponding edge of $B_R$. The resulting graph is precisely $C_R$,
which is a single cycle. Hence the reconstructed graph is a Hamilton
cycle.

Note that only the edges of $A_R$ and $B_R$ are removed in this construction, so every edge of $C'\setminus A_R$ and $C_R\setminus B_R$ remains in $C$, giving (ii) and (iii). In particular, $C$ contains $X_R\cup J_R$, which establishes (i). Finally, since every edge of $E(C_R)\setminus L_R$ is short and $L_R=J_R\cup B_R$, every edge of $E(C)\setminus (E(C')\cup X_R\cup J_R)$ lies in $E(C_R)\setminus L_R$ and is therefore short, yielding (iv).
\end{proof}

We link the connected components of $I(\mathcal S,N)$ together as follows.

\begin{lemma}\label{lem:interfacetree}
Let $\mathcal C_1,\ldots,\mathcal C_s$ be the connected components of $I(\mathcal S,N)$. There exists a tree $T$ with vertex set $\{\mathcal C_1,\ldots,\mathcal C_s\}$, together with a pair of adjacent $Q_4$-subcubes $\{Q,Q'\}$ assigned to each edge $\mathcal C_i\mathcal C_j\in E(T)$ with $Q\in\mathcal C_i$ and $Q'\in\mathcal C_j$, such that every subcube in $\mathcal S$ belongs to at most two assigned pairs.
\end{lemma}

\begin{proof}
Take a Hamilton path $P$ of the quotient hypercube $Q_{n-4}$, and label each vertex of $P$ by the component of $I(\mathcal S,N)$ containing the corresponding subcube in $\mathcal S$. Identifying all vertices with the same label yields a connected multigraph $H$ on $\{\mathcal C_1,\ldots,\mathcal C_s\}$ (possibly with loops and parallel edges), since $P$ is connected.

Choose a spanning tree $T$ of $H$. For each edge $\mathcal C_i\mathcal C_j\in E(T)$, take a corresponding edge of $P$ joining a vertex labeled $\mathcal C_i$ to a vertex labeled $\mathcal C_j$, and assign to $\mathcal C_i\mathcal C_j$ the pair $\{Q,Q'\}$ of adjacent $Q_4$-subcubes corresponding to the endpoints of that edge. Since every vertex of $P$ is incident with at most two edges of $P$, every subcube in $\mathcal S$ belongs to at most two assigned pairs.
\end{proof}

For any two adjacent $Q_4$-subcubes $Q,Q'\in\mathcal S$, each vertex $x\in V(Q)$ corresponds to its unique neighbor $x'\in V(Q')$ in $Q_n$, and each edge $xy\in E(Q)$ corresponds to the same edge of $Q_4$ as $x'y'\in E(Q')$, which we call its \emph{twin edge} in $Q'$. Note that both $xx'$ and $yy'$ lie in $E(Q_n)$. Throughout the remainder of this section, whenever we form the sets $\Phi(L)$ and $\Gamma_L(e)$ from Section~\ref{sec:q4transition} or apply Lemma~\ref{lem:q4transition} to matchings in different subcubes of $\mathcal S$, we view their edges in $Q_4$ under this identification. The following lemma merges two disjoint cycles containing an edge and its twin edge.

\begin{lemma}\label{lem:switch}
Let $Q,Q'\in\mathcal S$ be adjacent $Q_4$-subcubes, and let $xy\in E(Q)$ and its twin edge $x'y'\in E(Q')$ lie in two vertex-disjoint cycles $C_1$ and $C_2$, respectively. Then $(C_1\cup C_2)-\{xy,x'y'\}+\{xx',yy'\}$ is a single cycle on $V(C_1)\cup V(C_2)$ with $xx',yy'\in E(Q_n)$.
\end{lemma}

\begin{proof}
The graph $(C_1-xy)\cup(C_2-x'y')$ consists of two vertex-disjoint paths joining $x$ to $y$ and $x'$ to $y'$, respectively, and adding $xx',yy'\in E(Q_n)$ joins them into a single cycle on $V(C_1)\cup V(C_2)$.
\end{proof}

We root the tree $T$ from Lemma \ref{lem:interfacetree} at an arbitrary component $\mathcal C_0$. For each non-root component $\mathcal C$ with parent $\mathcal C'$ in $T$, let $\{Q_{\mathcal C},Q'\}$ be the pair of adjacent subcubes assigned to $\mathcal C\mathcal C'\in E(T)$ with $Q_{\mathcal C}\in\mathcal C$ and $Q'\in\mathcal C'$. Applying Lemma~\ref{lem:rootedreduction} to $\mathcal C$ with root subcube $Q_{\mathcal C}$ leaves a balanced matching $P_{\mathcal C}$ on $Q_{\mathcal C}$, which we extend by short edges to a short-maximal balanced matching $\widehat P_{\mathcal C}$ (as in Lemma~\ref{lem:short-maximal-completion}).

\begin{lemma}\label{lem:subtree}
Let $\mathcal C$ be a non-root component of $T$, and let $T_{\mathcal C}$ be the subtree of $T$ rooted at $\mathcal C$. For every $e\in\Phi(\widehat P_{\mathcal C})$, there exists a Hamilton cycle $C$ on the vertices of all subcubes belonging to $T_{\mathcal C}$ such that
\begin{enumerate}[label=(\roman*)]
    \item every edge of $N$ with both endpoints in $V(C)$ belongs to $C$;
    \item $E(C)\setminus N\subseteq E(Q_n)$;
    \item $e\in E(C)\setminus N$.
\end{enumerate}
\end{lemma}

\begin{proof}
We proceed by induction on $|V(T_{\mathcal C})|$. We first construct a Hamilton cycle on $Q_{\mathcal C}$. Of the at most two assigned pairs containing $Q_{\mathcal C}$ given by Lemma~\ref{lem:interfacetree}, one connects $\mathcal C$ to its parent in $T$, so at most one connects $\mathcal C$ to a child component.
If no child is assigned to $Q_{\mathcal C}$, since $e\in\Phi(\widehat P_{\mathcal C})$, choose a Hamilton extension $C_{Q_{\mathcal C}}$ of $\widehat P_{\mathcal C}$ containing $e$. If one child $\mathcal D$ is assigned to $Q_{\mathcal C}$, Lemma~\ref{lem:q4transition} gives an edge $f\in\Gamma_{\widehat P_{\mathcal C}}(e)\cap\Phi(\widehat P_{\mathcal D})$. Choose a Hamilton extension $C_{Q_{\mathcal C}}$ of $\widehat P_{\mathcal C}$ containing both $e$ and $f$, and apply the induction hypothesis to $\mathcal D$ with the twin edge of $f$ in $Q_{\mathcal D}$ to obtain a Hamilton cycle $C_{\mathcal D}$ on the subtree rooted at $\mathcal D$.

Next we restore the deleted subcubes of $\mathcal C$ in the reverse order of Lemma~\ref{lem:rootedreduction}. When restoring a subcube $R\ne Q_{\mathcal C}$, take the corresponding matchings $X_R,J_R,A_R,B_R$ and $L_R=J_R\cup B_R$, and extend $L_R$ by short edges to a short-maximal balanced matching $\widehat L_R$ by Lemma~\ref{lem:short-maximal-completion}. It follows from Lemma \ref{lem:interfacetree} that $R$ is paired with subcubes from at most two child components of $\mathcal C$.
\begin{itemize}
    \item If no child is assigned to $R$, choose any Hamilton extension $C_R$ of $\widehat L_R$.
    \item If one child $\mathcal D$ is assigned to $R$, pick any $a\in\Phi(\widehat L_R)$ and use Lemma~\ref{lem:q4transition} to choose $f\in\Gamma_{\widehat L_R}(a)\cap\Phi(\widehat P_{\mathcal D})$. Choose a Hamilton extension $C_R$ of $\widehat L_R$ containing $f$, and apply the induction hypothesis to $\mathcal D$ with the twin edge of $f$ in $Q_{\mathcal D}$ to obtain a Hamilton cycle $C_{\mathcal D}$ on the subtree rooted at $\mathcal D$.
    \item If two children $\mathcal D_1,\mathcal D_2$ are assigned to $R$, pick any $a\in\Phi(\widehat L_R)$, then use Lemma~\ref{lem:q4transition} first to choose $f_1\in\Gamma_{\widehat L_R}(a)\cap\Phi(\widehat P_{\mathcal D_1})$ and then to choose $f_2\in\Gamma_{\widehat L_R}(f_1)\cap\Phi(\widehat P_{\mathcal D_2})$. By definition of $\Gamma_{\widehat L_R}(f_1)$, the edges $f_1,f_2$ are distinct and lie together in $E(C_R)\setminus\widehat L_R$ for some Hamilton extension $C_R$ of $\widehat L_R$. Apply the induction hypothesis to $\mathcal D_1$ and $\mathcal D_2$ with the twin edges of $f_1$ and $f_2$ in $Q_{\mathcal D_1}$ and $Q_{\mathcal D_2}$ to obtain Hamilton cycles $C_{\mathcal D_1}$ and $C_{\mathcal D_2}$.
\end{itemize}
In each case, restore $R$ using Lemma~\ref{lem:controlledsplice}. Since every edge of $\widehat L_R\setminus L_R$ and $E(C_R)\setminus\widehat L_R$ is short, $C_R$ is also a Hamilton extension of $L_R$, so all edges added outside $X_R$ and $J_R$ lie in $E(Q_n)$.

We verify that $e$ and every chosen child edge $f$ remain in the cycle throughout the restoration. In Lemma~\ref{lem:controlledsplice}, the only edges deleted when restoring a subcube $R$ are those of $A_R$ and $B_R$. An edge chosen inside $R$ lies in $\Phi(\widehat L_R)$, so it does not belong to $\widehat L_R$ and hence does not belong to $B_R$. Suppose for contradiction that an edge $f$ chosen earlier inside a subcube $Q$ belongs to $A_R$ for some subcube $R$ restored after $Q$. Then in Lemma~\ref{lem:rootedreduction}, $R$ was deleted before $Q$, so $A_R$ was already in the matching when $Q$ was deleted (or when only $Q_{\mathcal C}$ remained). Since both endpoints of $f$ lie in $Q$, this implies $f\in J_Q\subseteq L_Q\subseteq\widehat L_Q$ if $Q\ne Q_{\mathcal C}$, or $f\in P_{\mathcal C}\subseteq\widehat P_{\mathcal C}$ if $Q=Q_{\mathcal C}$, contradicting $f\in\Phi(\widehat L_Q)$ or $f\in\Phi(\widehat P_{\mathcal C})$. For the same reason, $e$ and every chosen child edge lie outside $N$.

When all subcubes of $\mathcal C$ have been restored, we obtain a Hamilton cycle on the vertices of all subcubes in $\mathcal C$ containing every edge of $N$ in $\mathcal C$, the edge $e$, and the chosen edge for each child component of $\mathcal C$. Moreover, all remaining edges of this cycle lie in $E(Q_n)$. Finally, merge the child-subtree cycles into this cycle one by one using Lemma~\ref{lem:switch} on each chosen child edge and its twin edge. Since the two edges chosen in the same subcube are distinct and $e$ is distinct from all of them, none of these steps deletes an edge needed by another, and $e$ stays in the resulting cycle $C$. This establishes (i)-(iii).
\end{proof}

\begin{theorem}\label{thm:stitching}
For $n\ge 4$, let $\mathcal S$ be a $Q_4$-partition of $Q_n$, and let $N$ be a matching in $K(Q_n)$ such that $V(N)\cap V(Q)$ is balanced for every $Q\in\mathcal S$. Then $N$ is $K(Q_n)$-extendable.
\end{theorem}

\begin{proof}
Let $\mathcal C_1,\ldots,\mathcal C_s$ be the connected components of $I(\mathcal S,N)$, let $T$ be the tree from Lemma \ref{lem:interfacetree}, and root $T$ at an arbitrary component $\mathcal C_0$. For each non-root component $\mathcal C$, let $Q_{\mathcal C}$, $P_{\mathcal C}$, and $\widehat P_{\mathcal C}$ be defined as in the paragraph preceding Lemma~\ref{lem:subtree}, so that Lemma~\ref{lem:subtree} applies to every non-root component of $T$.

Fix an arbitrary subcube $Q_0\in\mathcal C_0$ and apply Lemma~\ref{lem:rootedreduction} to $\mathcal C_0$ with root subcube $Q_0$. Let $P_0$ be the resulting balanced matching on $Q_0$, and extend it by short edges to a short-maximal balanced matching $\widehat P_0$ using Lemma~\ref{lem:short-maximal-completion}. By Lemma~\ref{lem:interfacetree}, $Q_0$ is paired with subcubes from at most two child components of $\mathcal C_0$. Arguing exactly as for a restored subcube $R$ in the proof of Lemma~\ref{lem:subtree} (with $\widehat P_0$ in place of $\widehat L_R$ and Lemma~\ref{lem:subtree} in place of the induction hypothesis), we choose a Hamilton extension $C_{Q_0}$ of $\widehat P_0$, together with zero, one, or two distinct edges of $E(C_{Q_0})\setminus\widehat P_0$ and corresponding child-subtree cycles from Lemma~\ref{lem:subtree}.

Next we restore all deleted subcubes $R\ne Q_0$ of $\mathcal C_0$ in the reverse order of Lemma~\ref{lem:rootedreduction}, following the exact same construction via Lemma~\ref{lem:controlledsplice} as in Lemma~\ref{lem:subtree}. The same argument shows that none of the chosen child edges lies in $N$ or is deleted during the restoration. Once all subcubes of $\mathcal C_0$ have been restored, merge all child-subtree cycles into the cycle on $\mathcal C_0$ one by one using Lemma~\ref{lem:switch} on each chosen child edge and its twin edge. Since $T$ is a tree and the two edges chosen in any subcube are distinct, no step deletes an edge needed by another. Because $\mathcal C_0$ is the root of $T$, the resulting cycle $C$ spans all vertices of $Q_n$ and satisfies $N\subseteq E(C)$ and $E(C)\setminus N\subseteq E(Q_n)$. Hence $N$ is $K(Q_n)$-extendable.
\end{proof}

\section{Proof of the main theorem}
\label{sec:main-proof}

\begin{proof}[Proof of Theorem~\ref{thm:main}]
Let $M\subseteq E(Q_n)$ be a matching satisfying $|M|\le\lfloor n^2/12+2n/15\rfloor$. We first handle the small dimensions. For $n=2,3$, we have $\lfloor n^2/12+2n/15\rfloor=0,1$, respectively, so the case $n=2$ is trivial, and for $n=3$ the matching contains at most one edge, which lies in a Hamilton cycle of $Q_3$. For $n=4,5$, the result follows from Theorem~\ref{thm:3n-10}. For $6\le n\le40$, one checks directly that $\lfloor n^2/12+2n/15\rfloor\le4n-21$, so Theorem~\ref{thm:4n-21} applies.

It remains to consider $n\ge41$. By Theorem~\ref{thm:balancing}, there exist $D\subseteq[n]$ with $|D|=4$ and a matching $F\subseteq E(Q_n)$ such that $V(F)\cap V(M)=\emptyset$, every edge of $F$ has dimension outside $D$, and $V(M\cup F)\cap V(Q)$ is balanced for every $Q\in\mathcal S_D$. Since $M$ and $F$ are vertex-disjoint matchings, $N:=M\cup F$ is a matching in $K(Q_n)$. Applying Theorem~\ref{thm:stitching} to the $Q_4$-partition $\mathcal S_D$ shows that $N$ is $K(Q_n)$-extendable, so there exists a Hamilton cycle $C$ of $K(Q_n)$ such that $N\subseteq E(C)$ and $E(C)\setminus N\subseteq E(Q_n)$. Since $M,F\subseteq E(Q_n)$, we have $N\subseteq E(Q_n)$ and hence $E(C)\subseteq E(Q_n)$. Thus $C$ is a Hamilton cycle of $Q_n$ containing $M$.
\end{proof}

\bibliographystyle{elsarticle-num-alpha} 
\bibliography{ref}

@article{AliAliYang2026Size,
  author  = {Ali, Abid and Ali, Gohar and Yang, Weihua},
  title   = {Extending the size of matchings to {H}amiltonian cycles in hypercubes},
  journal = {Journal of Interconnection Networks},
  volume  = {26},
  number  = {4},
  pages   = {2550021},
  year    = {2026}
}

@article{CahaKoubek2006,
  author  = {Caha, Rostislav and Koubek, V{\'a}clav},
  title   = {Hamiltonian cycles and paths with a prescribed set of edges in hypercubes and dense sets},
  journal = {Journal of Graph Theory},
  volume  = {51},
  number  = {2},
  pages   = {137--169},
  year    = {2006}
}

@article{ChenShin1987,
  author  = {Chen, Ming-Syan and Shin, Kang G.},
  title   = {Processor allocation in an {$N$}-cube multiprocessor using {G}ray codes},
  journal = {IEEE Transactions on Computers},
  volume  = {C-36},
  number  = {12},
  pages   = {1396--1407},
  year    = {1987}
}

@article{Cheng2019BalancedPrescribed,
  author  = {Cheng, Dongqin},
  title   = {Hamiltonian paths and cycles pass through prescribed edges in the balanced hypercubes},
  journal = {Discrete Applied Mathematics},
  volume  = {262},
  pages   = {56--71},
  year    = {2019}
}

@article{Dvorak2005,
  author  = {Dvo\v{r}\'{a}k, Tom\'{a}\v{s}},
  title   = {Hamiltonian cycles with prescribed edges in hypercubes},
  journal = {SIAM Journal on Discrete Mathematics},
  volume  = {19},
  number  = {1},
  pages   = {135--144},
  year    = {2005}
}

@article{Dvorak2016LongCycles,
  author  = {Dvo\v{r}\'{a}k, Tom\'{a}\v{s}},
  title   = {Matchings of quadratic size extend to long cycles in hypercubes},
  journal = {Discrete Mathematics \& Theoretical Computer Science},
  volume  = {18},
  number  = {3},
  pages   = {\#12},
  year    = {2016}
}

@article{Dvorak2019,
  author  = {Dvo\v{r}\'{a}k, Tom\'{a}\v{s} and Fink, Ji\v{r}\'{i}},
  title   = {Gray codes extending quadratic matchings},
  journal = {Journal of Graph Theory},
  volume  = {90},
  number  = {2},
  pages   = {123--136},
  year    = {2019}
}

@article{DvorakGregor2007,
  author  = {Dvo\v{r}\'{a}k, Tom\'{a}\v{s} and Gregor, Petr},
  title   = {Hamiltonian paths with prescribed edges in hypercubes},
  journal = {Discrete Mathematics},
  volume  = {307},
  number  = {16},
  pages   = {1982--1998},
  year    = {2007}
}

@article{FINK2007,
  author  = {Fink, Ji\v{r}\'{i}},
  title   = {Perfect matchings extend to {H}amilton cycles in hypercubes},
  journal = {Journal of Combinatorial Theory, Series B},
  volume  = {97},
  number  = {6},
  pages   = {1074--1076},
  year    = {2007}
}

@inproceedings{FinkHotmar2026FiveDirections,
  author    = {Fink, Ji\v{r}\'{i} and Hotmar, Vojt\v{e}ch},
  title     = {Matchings with five directions in hypercubes extend to {H}amilton cycles and paths with prescribed ends},
  booktitle = {Graph-Theoretic Concepts in Computer Science (WG 2025)},
  editor    = {Fernau, Henning and Kindermann, Philipp},
  series    = {Lecture Notes in Computer Science},
  volume    = {16124},
  pages     = {258--269},
  publisher = {Springer},
  year      = {2026}
}

@article{FinkMutze2025LongCycles,
  author  = {Fink, Ji\v{r}\'{i} and M\"{u}tze, Torsten},
  title   = {Matchings in hypercubes extend to long cycles},
  journal = {SIAM Journal on Discrete Mathematics},
  volume  = {39},
  number  = {3},
  pages   = {1826--1854},
  year    = {2025}
}

@article{Harper1964,
  author  = {Harper, L. H.},
  title   = {Optimal assignments of numbers to vertices},
  journal = {Journal of the Society for Industrial and Applied Mathematics},
  volume  = {12},
  number  = {1},
  pages   = {131--135},
  year    = {1964}
}

@article{LuWang2019Balanced,
  author  = {L\"{u}, Huazhong and Wang, Fan},
  title   = {Hamiltonian paths passing through prescribed edges in balanced hypercubes},
  journal = {Theoretical Computer Science},
  volume  = {761},
  pages   = {23--33},
  year    = {2019}
}

@misc{LuWu2026NP,
  author        = {L\"{u}, Huazhong and Wu, Tingzeng},
  title         = {On the complexity of extending prescribed linear forests to {H}amiltonian cycles in hypercubes},
  year          = {2026},
  eprint        = {2611.11476},
  archivePrefix = {arXiv}
}

@article{RuskeySavage1993,
  author  = {Ruskey, Frank and Savage, Carla D.},
  title   = {Hamilton cycles that extend transposition matchings in {C}ayley graphs of {$S_n$}},
  journal = {SIAM Journal on Discrete Mathematics},
  volume  = {6},
  number  = {1},
  pages   = {152--166},
  year    = {1993}
}

@article{Savage1997,
  author  = {Savage, Carla D.},
  title   = {A survey of combinatorial {G}ray codes},
  journal = {SIAM Review},
  volume  = {39},
  number  = {4},
  pages   = {605--629},
  year    = {1997}
}

@inproceedings{Stewart2011,
  author    = {Stewart, Iain A.},
  title     = {Hamiltonian cycles through prescribed edges in {$k$}-ary {$n$}-cubes},
  booktitle = {Combinatorial Optimization and Applications (COCOA 2011)},
  series    = {Lecture Notes in Computer Science},
  volume    = {6831},
  pages     = {82--97},
  publisher = {Springer},
  year      = {2011}
}

@article{WANG2019,
  author  = {Wang, Fan and Sun, Wuyang},
  title   = {Perfect matchings extend to two or more {H}amiltonian cycles in hypercubes},
  journal = {Discrete Mathematics},
  volume  = {342},
  number  = {2},
  pages   = {505--510},
  year    = {2019}
}

@article{WangZhang2014,
  author  = {Wang, Fan and Zhang, Heping},
  title   = {Prescribed matchings extend to {H}amiltonian cycles in hypercubes with faulty edges},
  journal = {Discrete Mathematics},
  volume  = {321},
  pages   = {35--44},
  year    = {2014}
}

@article{Wang2016small,
  author  = {Wang, Fan and Zhang, Heping},
  title   = {Small matchings extend to {H}amiltonian cycles in hypercubes},
  journal = {Graphs and Combinatorics},
  volume  = {32},
  number  = {1},
  pages   = {363--376},
  year    = {2016}
}

@article{FWWZ,
  author  = {Wang, Fan and Zhao, Weisheng},
  title   = {Matchings extend to {H}amiltonian cycles in $5$-cube},
  journal = {Discussiones Mathematicae Graph Theory},
  volume  = {38},
  pages   = {217--231},
  year    = {2018}
}

@article{SWFW,
  author  = {Wang, Shujia and Wang, Fan},
  title   = {A kind of matchings extend to {H}amiltonian cycles in hypercubes},
  journal = {RAIRO-Operations Research},
  volume  = {58},
  pages   = {5237--5254},
  year    = {2024}
}

@article{Wiener2007,
  author  = {Wiener, G\'{a}bor},
  title   = {Edge multiplicity and other trace functions},
  journal = {Electronic Notes in Discrete Mathematics},
  volume  = {29},
  pages   = {491--495},
  year    = {2007}
}

@article{YangZhang2022TPDS,
  author  = {Yang, Yuxing and Zhang, Lingling},
  title   = {Hamiltonian paths of {$k$}-ary {$n$}-cubes avoiding faulty links and passing through prescribed linear forests},
  journal = {IEEE Transactions on Parallel and Distributed Systems},
  volume  = {33},
  number  = {7},
  pages   = {1752--1760},
  year    = {2022}
}
\end{document}